\providecommand{\classoptions}{preprint,12pt,nopreprintline}
\providecommand{\withappendix}{true}
\begingroup\edef\x{\endgroup\noexpand\documentclass[\classoptions,authoryear]{elsarticle}}\x

\usepackage{amsmath,amssymb,amsthm}
\usepackage{url}
\usepackage{tikz}
\usetikzlibrary{calc}
\usepackage[colorlinks=true,linkcolor=blue!60!black,citecolor=green!40!black,urlcolor=blue!60!black,
  bookmarksnumbered=true]{hyperref}
\usepackage[capitalise,nameinlink]{cleveref}  %
\crefname{theorem}{Theorem}{Theorems}
\crefname{lemma}{Lemma}{Lemmas}
\crefname{proposition}{Proposition}{Propositions}
\crefname{corollary}{Corollary}{Corollaries}
\crefname{remark}{Remark}{Remarks}
\crefname{example}{Example}{Examples}
\crefname{section}{Section}{Sections}
\crefname{subsection}{Section}{Sections}
\crefname{figure}{Figure}{Figures}
\newtheorem{theorem}{Theorem}
\newtheorem{lemma}[theorem]{Lemma}
\newtheorem{proposition}[theorem]{Proposition}
\newtheorem{corollary}[theorem]{Corollary}
\theoremstyle{definition}
\newtheorem{example}{Example}
\newtheorem{appexample}[theorem]{Example}%
\newtheorem{remark}[theorem]{Remark}

\DeclareMathOperator{\conv}{conv}
\DeclareMathOperator{\cone}{cone}
\DeclareMathOperator{\relint}{relint}
\DeclareMathOperator{\lin}{lin}
\DeclareMathOperator{\supp}{supp}
\DeclareMathOperator{\rec}{rec}
\DeclareMathOperator{\interior}{int}
\DeclareMathOperator{\spn}{span}
\newcommand{\persp}{\overline{\operatorname{persp}}}
\newcommand{\R}{\mathbb{R}}
\newcommand{\E}{\mathbb{E}}
\newcommand{\T}{^{\top}}
\newcommand{\Vaff}{V^{\mathrm{aff}}}
\newcommand{\Vad}{V^{\mathrm{ad}}}
\newcommand{\cP}{\mathcal{P}}
\newcommand{\cR}{\mathcal{R}}
\newcommand{\one}{\mathbf{1}}
\newcommand{\otmin}{\otimes_{\min}}
\newcommand{\otmax}{\otimes_{\max}}
\newcommand{\Zh}{\hat Z}
\newcommand{\stackmat}[2]{\left[\begin{smallmatrix}#1\\ #2\end{smallmatrix}\right]}
\newcommand{\Kmin}{\mathcal{K}_{\min}}
\newcommand{\Kmax}{\mathcal{K}_{\max}}

\begin{document}
\def\yes{true}\edef\appflag{\withappendix}
\newcommand{\appref}[2]{\ifx\appflag\yes\ref{#1}\else#2\fi}
\newcommand{\apprefc}[2]{\ifx\appflag\yes\cref{#1}\else#2\fi}

\begin{frontmatter}

\title{When is affine recourse universally exact in two-stage robust linear programs?}

\author[aff1]{Vincent Leclère}
\ead{vincent.leclere@enpc.fr}
\affiliation[aff1]{organization={CERMICS, CNRS, ENPC, Institut Polytechnique de Paris},
  city={Marne-la-Vallée}, country={France}}

\begin{abstract}
Affine decision rules are a standard tractable approach for two-stage robust linear programs.
We characterize when they are exact, that is, when they attain the fully adaptive worst-case value, for whole classes of instances with fixed recourse, compact convex uncertainty sets such as polytopes and ellipsoids, and a right-hand side that depends affinely on the uncertainty in every constraint, sign constraints included.
The results extend to worst-case expected costs over distributions with a given compact convex support and mean.

More precisely, let $D$ be the dual feasible set of the recourse problem.
Affine rules are exact for every compact convex uncertainty set and every right-hand side if and only if the closed perspective cone of $D$ is simplicial, which for bounded $D$ means that $D$ is a simplex.
When this condition fails, affine rules are not exact on the unit square for some right-hand side, whereas they are always exact on one-dimensional uncertainty sets.
More generally, for a fixed uncertainty set, affine rules are exact for every right-hand side if and only if the set is a simplex or the closed perspective cone of $D$ is simplicial.
When some right-hand sides are fixed, these conditions remain sufficient but need not be necessary, except that the first one remains necessary for sign constraints with nonnegative costs.
\end{abstract}


\end{frontmatter}

\section{Introduction}\label{sec:intro}
Affine decision rules $y(\xi)=y_0+Y\xi$ turn a two-stage robust linear program into a single-stage one, the affinely adjustable robust counterpart \citep{BenTalGoryashkoGuslitzerNemirovski2004}, but they can be very conservative.
It is therefore useful to know when they are exact and, if not, whether the recourse structure or the uncertainty set is responsible.
Two sufficient conditions are known. Either the uncertainty set is a simplex \citep{BertsimasGoyal2012}, or the dual feasible set of the recourse problem is, in essence, a simplex \citep{ElHousniGoyal2017}.
We show that, for a given compact convex uncertainty set, these are the only ones when every right-hand side may vary.

We consider two-stage robust linear programs with fixed recourse,
\begin{gather*}
\min_{x\in X}\ c\T x+\max_{\xi\in C}\ \dot V_r(\xi),\\
\text{where}\quad \dot V_r(\xi)=\min_{y}\{q\T y \mid By\ge r(\xi)\},
\end{gather*}
with $r(\xi)=h(\xi)-A(\xi)x$, where $h$ and $A$ are affine in the uncertain parameter $\xi\in C\subset\R^d$.
We call $\dot V_r(\xi)$ the \emph{pointwise recourse cost} at $\xi$.
For a fixed first-stage decision $x$, it is the value of a linear program (LP) whose right-hand side $r$ is affine in $\xi$.
We therefore fix $B\in\R^{m\times n}$, with rows $B_i$, and $q\in\R^n$, and consider an affine $r(\xi)=r_0+R\xi$.
For a nonempty compact convex set $C\subset\R^d$, such as a polytope or an ellipsoid, we compare the fully adaptive and the affine worst-case recourse costs:
\begin{gather}
\Vad_r(C)=\max_{\xi\in C}\dot V_r(\xi),\label{eq:V}\\
\Vaff_r(C)=\inf_{y_0,Y}\Bigl\{\max_{\xi\in C}q\T y(\xi) \Bigm| y(\xi)=y_0+Y\xi,\notag\\
\hspace{9em} By(\xi)\ge r(\xi)\ \ \forall\xi\in C\Bigr\}.\label{eq:Vaff}
\end{gather}
As affine rules are special cases of adaptive rules, we have $\Vaff_r(C)\ge \Vad_r(C)$.
We say that affine rules are \emph{exact} for $(r,C)$ if $\Vaff_r(C)=\Vad_r(C)$, and that affine recourse is \emph{universally exact} for $(B,q)$ if affine rules are exact for every $d\ge1$, every affine $r$ and every compact convex set $C\subset\R^d$.
If affine rules are exact for every affine $r$ on $C$, the affinely adjustable robust counterpart and the two-stage problem have the same cost at every first-stage decision, hence the same optimal value and first-stage solutions.
Throughout, the dual feasible set of the recourse problem,
\[
D=\{\lambda\in\R^m \mid \lambda\ge0,\ B\T\lambda=q\},
\]
is assumed nonempty.

We start with a simple example.

\begin{figure}[t]
\centering
\ifdim\linewidth<300pt
  \def\figsqA{1.9cm}\def\figsqBs{2.9cm}\def\figsqBx{2.0cm}\def\figsqBy{1.4cm}\def\figsqCs{7.3cm}\def\figsqCu{1}%
\else
  \def\figsqA{2.4cm}\def\figsqBs{3.7cm}\def\figsqBx{2.6cm}\def\figsqBy{1.8cm}\def\figsqCs{9.4cm}\def\figsqCu{1.25}%
\fi
\setbox0\hbox{%
\begin{tikzpicture}[
  pt/.style={circle,fill=black,inner sep=1.1pt},
  ctr/.style={circle,fill=white,draw,inner sep=1.1pt},
  lbl/.style={font=\small}]
\begin{scope}[x=\figsqA,y=\figsqA]
  \fill[gray!12] (0,0) rectangle (1,1);
  \draw (0,0) rectangle (1,1);
  \draw[very thick] (0,0) -- (1,1);
  \draw[very thick,dashed] (1,0) -- (0,1);
  \foreach \p in {(0,0),(1,1),(1,0),(0,1)} \node[pt] at \p {};
  \node[ctr] at (0.5,0.5) {};
  \node[lbl,anchor=north] at (0,-0.02) {$y_1\ge1$};
  \node[lbl,anchor=south] at (1,1.02) {$y_1\ge1$};
  \node[lbl,anchor=north] at (1,-0.02) {$y_2\ge1$};
  \node[lbl,anchor=south] at (0,1.02) {$y_2\ge1$};
\end{scope}
\node[lbl] at ($(0.5*\figsqA,-0.85cm)$) {(a) $C=[0,1]^2$};
\begin{scope}[xshift=\figsqBs,x=\figsqBx,y=\figsqBy]
  \draw[->] (0,0) -- (1.12,0) node[lbl,anchor=west] {$t$};
  \draw[->] (0,0) -- (0,1.4);
  \foreach \x/\l in {0/0,0.5/\tfrac12,1/1} \draw (\x,0) -- (\x,-0.04) node[lbl,anchor=north] {$\l$};
  \draw (0,1) -- (-0.03,1) node[lbl,anchor=east] {$1$};
  \draw[dotted] (0.5,0) -- (0.5,1);
  \draw[line width=1.6pt,gray] (0,1) -- (1,1);
  \draw[very thick] (0,1) -- (0.5,0) -- (1,1);
  \node[pt] at (0.5,1) {};
  \node[ctr] at (0.5,0) {};
  \node[lbl,anchor=south,gray!70!black] at (0.5,1.03) {affine $y_1$};
  \node[lbl,anchor=west] at (0.82,0.42) {$|2t-1|$};
\end{scope}
\node[lbl] at ($(\figsqBs+0.5*\figsqBx,-0.85cm)$) {(b) $\xi=(t,t)$};
\begin{scope}[xshift=\figsqCs,x={(\figsqCu cm,0cm)},y={(0.5*\figsqCu cm,0.4*\figsqCu cm)},z={(0cm,1.5*\figsqCu cm)}]
  \coordinate (O) at (0,0,0);
  \coordinate (P1) at (-0.8,-0.8,1); \coordinate (P2) at (0.8,-0.8,1);
  \coordinate (P3) at (0.8,0.8,1); \coordinate (P4) at (-0.8,0.8,1);
  \foreach \P in {P1,P2,P3,P4} \draw[gray] (O) -- (\P);
  \draw[fill=gray!25,draw=black,thick] (P1) -- (P2) -- (P3) -- (P4) -- cycle;
  \draw[dashed] (P1) -- (P3); \draw[dashed] (P2) -- (P4);
  \foreach \P in {P1,P2,P3,P4} \node[pt] at (\P) {};
  \node[ctr] at (0,0,1) {};
  \node[lbl,anchor=north east,inner sep=1pt] at (P1) {$e_1{+}e_3$};
  \node[lbl,anchor=north west,inner sep=1pt,xshift=3pt,fill=white] at (P2) {$e_1{+}e_4$};
  \node[lbl,anchor=south west,inner sep=1pt] at (P3) {$e_2{+}e_4$};
  \node[lbl,anchor=south east,inner sep=1pt] at (P4) {$e_2{+}e_3$};
  \node[ctr] at (O) {};
\end{scope}
\node[lbl] at (\figsqCs,-0.85cm) {(c) $\persp(D)$};
\end{tikzpicture}}%
\ifdim\wd0>\linewidth\resizebox{\linewidth}{!}{\box0}\else\box0\fi
\caption{Example~\ref{ex:square}. (a) At the endpoints of the solid diagonal, the rows $y_1\ge\pm(\xi_1+\xi_2-1)$ force $y_1\ge1$, and at those of the dashed one, the rows $y_2\ge\pm(\xi_1-\xi_2)$ force $y_2\ge1$. (b) Along the solid diagonal, a feasible $y_1$ lies above $|2t-1|=\dot V_r(t,t)$ (black). An affine $y_1$ that is at least $1$ at $t=0$ and $t=1$ is at least $1$ at $t=\frac12$ (gray). The same holds for $y_2$ along the dashed diagonal, so every feasible affine rule costs at least $2$ at the center (circle), whereas $\Vad_r(C)=1$. (c) The non-simplicial cone $\persp(D)$, drawn in the span of $D\times\{1\}$, with the vertices of $D$ labeled.}
\label{fig:square}
\end{figure}
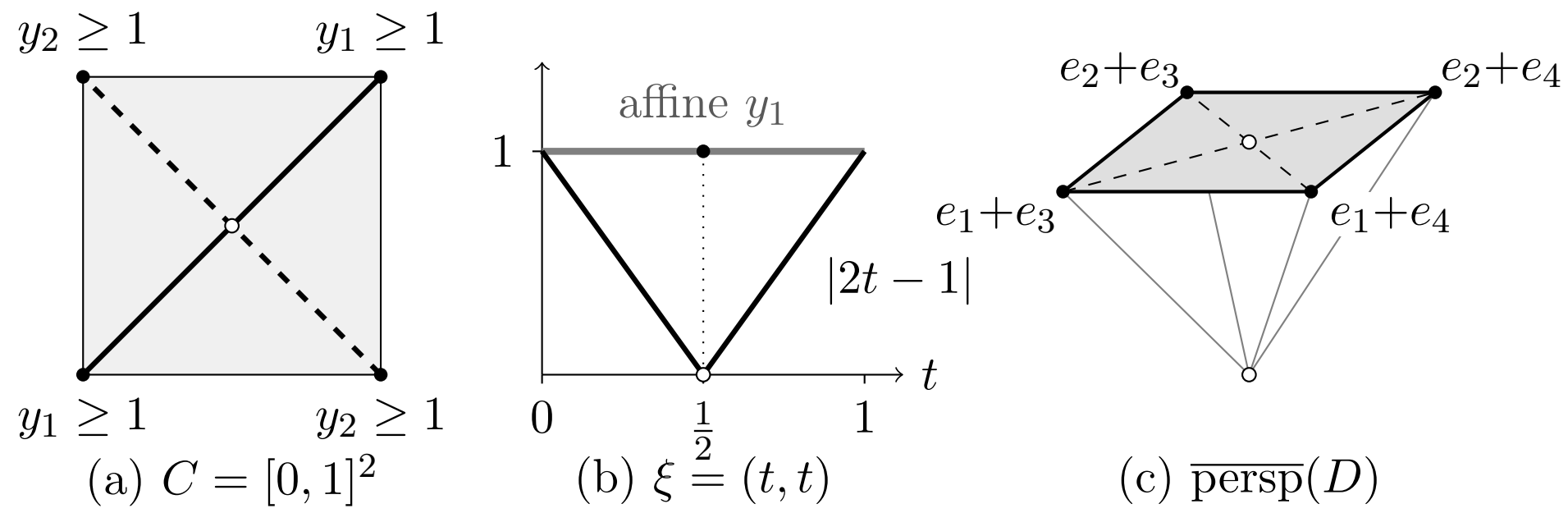

\begin{example}[a gap on the square]\label{ex:square}
Take $n=2$, $q=(1,1)$, the four rows $y_1\ge\pm(\xi_1+\xi_2-1)$ and $y_2\ge\pm(\xi_1-\xi_2)$ (rows~1 to~4, with the $+$ sign first), and $C=[0,1]^2$.
Then $\dot V_r(\xi)=|\xi_1+\xi_2-1|+|\xi_1-\xi_2|$ equals $1$ at the four vertices of $C$, so $\Vad_r(C)=1$.
A feasible rule satisfies $y_1(1,1)\ge1$ and $y_1(0,0)\ge1$.
If the rule is affine, $y_1(\frac12,\frac12)=\frac12y_1(1,1)+\frac12y_1(0,0)\ge1$, and likewise $y_2(\frac12,\frac12)\ge1$ from the scenarios $(1,0)$ and $(0,1)$.
Thus, the cost of any feasible affine rule at $(\frac12,\frac12)$ is at least $2>\Vad_r(C)$ (see \cref{fig:square}), and the static rule $y\equiv(1,1)$ attains this bound, so $\Vaff_r(C)=2$.
A fully adaptive rule, in contrast, can take $y=(0,0)$ at the center, where $\dot V_r=0$.
\end{example}

The argument can be generalized.
We aim to bound from below the cost of an affine rule at a point $\bar\xi$ by using the constraint of each row $i$ at a scenario $\zeta_i$, with a weight $\lambda_i\ge0$.
This is done by choosing a \emph{configuration}: weights $\lambda\in D$, scenarios $\zeta_i\in C$ and a point $\bar\xi\in C$ such that
\begin{equation}\label{eq:config}
\textstyle\sum_i\lambda_iB_{ij}\zeta_i=q_j\bar\xi\qquad\forall j\in[n]:=\{1,\dots,n\}.
\end{equation}
Each identity in~\eqref{eq:config} is in $\R^d$, and $\zeta_i$ plays no role when $\lambda_i=0$.
In \cref{ex:square}, $\lambda_i=\frac12$, each scenario $\zeta_i$ is the vertex of $C$ at which row~$i$ forces $y_1\ge1$ or $y_2\ge1$ (see \cref{fig:square}(a)), and $\bar\xi$ is the center of $C$.
Let $y(\xi)=y_0+Y\xi$ be feasible on $C$, and let $Y_j$ be the $j$th row of $Y$.
Then
\begin{align}
q\T y(\bar\xi)&=\sum_j\bigl(q_jy_{0,j}+Y_j\,q_j\bar\xi\bigr)\notag\\
&=\sum_j\sum_i\lambda_iB_{ij}\bigl(y_{0,j}+Y_j\zeta_i\bigr)\notag\\
&=\sum_i\lambda_iB_iy(\zeta_i)\ge\sum_i\lambda_ir_i(\zeta_i).\label{eq:weak}
\end{align}
The second equality uses $B\T\lambda=q$ and~\eqref{eq:config}, and the inequality uses $\lambda\ge0$ and the feasibility of $y$ at each $\zeta_i\in C$.
So every feasible affine rule costs at least the \emph{value} $\sum_i\lambda_ir_i(\zeta_i)$ of the configuration at $\bar\xi$.
By duality, these bounds are sharp, and $\Vaff_r(C)$ is the supremum of the values of configurations (see \cref{prop:strong}).
We call a configuration \emph{single-scenario} if $\zeta_i=\bar\xi$ for every $i$.
Its value is then $r(\bar\xi)\T\lambda$, the dual bound on $\dot V_r(\bar\xi)$, and the supremum of these values is $\Vad_r(C)$.
Further, a \emph{mixture} of single-scenario configurations $(\lambda^s,\xi^s)$, with weights $\alpha_s\ge0$ summing to $1$, is defined by
\begin{equation}\label{eq:mixture}
\lambda_i=\sum_s\alpha_s\lambda^s_i,\qquad
\lambda_i\zeta_i=\sum_s\alpha_s\lambda^s_i\,\xi^s,\qquad
\bar\xi=\sum_s\alpha_s\xi^s,
\end{equation}
where the middle identity defines $\zeta_i\in C$ when $\lambda_i>0$.
It is a configuration, since~\eqref{eq:config} is linear in $(\lambda_i\zeta_i)_i$ and $\bar\xi$, and, as $r$ is affine, its value is the average $\sum_s\alpha_s\,r(\xi^s)\T\lambda^s$, hence at most $\Vad_r(C)$.
Thus affine rules are exact on $C$ if and only if no configuration has value above $\Vad_r(C)$, and a gap $\Vaff_r(C)>\Vad_r(C)$ requires a configuration that is neither a mixture nor a limit of mixtures.

If the configuration of \cref{ex:square} were a mixture, each $\zeta_i$, an extreme point of $C$, would equal every $\xi^s$ with $\alpha_s\lambda^s_i>0$, and each $\lambda^s\in D=\{\lambda\in\R^4_+ \mid \lambda_1+\lambda_2=\lambda_3+\lambda_4=1\}$ has a positive coordinate in each pair of rows, so $\xi^s$ would be $(1,1)$ or $(0,0)$ and also $(1,0)$ or $(0,1)$.
So the configuration is not a mixture, which is what allows its value $2$ to exceed $\Vad_r(C)=1$.

On the other hand, if $D$ is a simplex, each vertex $\lambda^k$ has a row $i_k$ of its own, with $\lambda^k_{i_k}>0$ and $\lambda^{k'}_{i_k}=0$ for $k'\neq k$ (if $D\neq\{0\}$), since the facet of $D$ opposite $\lambda^k$ lies in a coordinate hyperplane.
The mixture that gives $\lambda^k$ the weight $\lambda_{i_k}/\lambda^k_{i_k}$ and the scenario $\zeta_{i_k}$ reproduces the configuration (see \cref{lem:factor}).
\Cref{thm:fixed} shows that, unless $C$ is a simplex or $D$ is (almost) one, some right-hand side gives a configuration with value above $\Vad_r(C)$.

\paragraph{Main results}
Our characterizations involve the (closed) perspective cone (or homogenization) of $D$:
\begin{align*}
\persp(D)&=\operatorname{cl}\{(t\lambda,t) \mid t>0,\ \lambda\in D\}\\
&=\{(w,t)\in\R^m\times\R \mid w\ge0,\ t\ge0,\ B\T w=tq\}.
\end{align*}
Recall that a cone is \emph{simplicial} if it is generated by linearly independent vectors, and that such a cone is polyhedral and pointed.
Note that if $D$ is bounded, $\persp(D)$ is simplicial if and only if $D$ is a simplex, which is not the case for \cref{ex:square} (see \cref{fig:square}(c)).

The following theorem shows that affine recourse is universally exact for $(B,q)$ if and only if $\persp(D)$ is simplicial.

\begin{theorem}\label{thm:main}
Let $B\in\R^{m\times n}$ and $q\in\R^n$ with $D\neq\emptyset$.
The following are equivalent:
\begin{enumerate}
\item[(i)] $\Vaff_r(C)=\Vad_r(C)$ for every $d\ge1$, every affine $r:\R^d\to\R^m$ and every compact convex set $C\subset\R^d$;
\item[(ii)] $\Vaff_r(C)=\Vad_r(C)$ for $C=[0,1]^2$ and every affine $r:\R^2\to\R^m$ (the square can be replaced by any one fixed convex quadrilateral $C\subset\R^2$);
\item[(iii)] $\persp(D)$ is a simplicial cone; equivalently, the number of vertices of $D$ plus the number of extreme rays of $\rec D$ equals $\dim D+1$.
\end{enumerate}
If (iii) fails, some affine $r:\R^2\to\R^m$ has $\dot V_r$ finite on $C=[0,1]^2$ and $\Vad_r(C)\le0<\Vaff_r(C)$.
If moreover $q=0$, then $\Vaff_r(C)=+\infty$.
\end{theorem}

For a fixed set $C$, the uncertainty set and the dual set play symmetric roles.

\begin{theorem}\label{thm:fixed}
Let $B\in\R^{m\times n}$ and $q\in\R^n$ with $D\neq\emptyset$, and let $C\subset\R^d$ be a compact convex set.
Then $\Vaff_r(C)=\Vad_r(C)$ for every affine $r:\R^d\to\R^m$ if and only if $C$ is a simplex or $\persp(D)$ is simplicial.
If neither holds, some affine $r$ has $\dot V_r$ finite on $C$ and $\Vad_r(C)\le0<\Vaff_r(C)$.
\end{theorem}

Since a simplex is a polytope, on a set $C$ that is not a polytope, such as an ellipsoid of dimension at least two, affine rules are exact for every affine $r$ if and only if $\persp(D)$ is simplicial.

Except for its clause on $q=0$, \cref{thm:main} follows from \cref{thm:fixed}, applied to every compact convex set for the ``if'' part, and to the square or to any convex quadrilateral for the ``only if'' part.
Since every compact convex set in $\R$ is a point or a segment, hence a simplex, \cref{thm:fixed} also shows that affine rules are exact for every $(B,q)$ when $d=1$, so (ii) cannot be weakened to $d=1$.
\Cref{thm:main} also has an elementary proof through the square (see \cref{lem:square}), whereas the necessity part of \cref{thm:fixed} for a general $C$ rests on a deeper result on tensor products of cones, \citet[Thm.~A]{AubrunLamiPalazuelosPlavala2021} (see \cref{sec:proofs}).

The necessity parts of \cref{thm:main,thm:fixed} vary the right-hand side of every row, including sign constraints, and necessity can fail when some rows keep a fixed right-hand side (see \cref{rem:restricted}).
With sign constraints and nonnegative costs, the characterization of \cref{thm:main} survives.

\begin{theorem}\label{thm:sign}
Let $H\in\R^{m_0\times n}$ and $q\in\R^n_+$, and take the rows $Hy\ge r(\xi)$ and $y\ge0$, where the sign rows keep the right-hand side $0$.
Let $\mathcal W=\{w\in\R^{m_0}_+ \mid H\T w\le q\}$.
Then $\Vaff_r(C)=\Vad_r(C)$ for every $d\ge1$, every affine $r:\R^d\to\R^{m_0}$ and every compact convex set $C\subset\R^d$ if and only if $\persp(\mathcal W)$ is simplicial, that is, if and only if $\persp(D)$ is simplicial.
If $\persp(D)$ is not simplicial, some polytope $C$ and some affine $r$ have $\dot V_r$ finite on $C$ and $\Vad_r(C)\le1<\Vaff_r(C)$.
\end{theorem}

The level $1$ replaces the level $0$ of \cref{thm:fixed}, since $(0,q)\in D$ gives $\dot V_r\ge0$.
The square test of \cref{thm:main} and the fixed-set characterization of \cref{thm:fixed} do not survive.
For the rows $y_i\ge r_i(\xi)$ and $y_i\ge0$ ($i=1,2$), with $q=(1,1)$, $\mathcal W=[0,1]^2$ is not a simplex, yet affine rules are exact on every parallelogram for every $r$, while some pentagon has a gap (see the online appendix, \S\appref{app:covering}{A.5}).
For these rows, necessity also needs right-hand sides of both signs, since $y=r$ is exact whenever $r\ge0$.
Other matrices $H$ have gaps with nonnegative right-hand sides, as in \citet{BertsimasGoyal2012} and \citet{Chen2026SSRN}.

The dichotomy of \cref{thm:fixed} also holds beyond the robust setting, when the recourse cost is evaluated in expectation under the worst distribution with a given support and mean.
For a compact convex set $\Xi\subset\R^d$ and $\mu\in\Xi$, let $\cP(\Xi,\mu)$ be the set of probability measures $P$ with $P(\Xi)=1$ and $\E_P\xi=\mu$.
An affine rule has the same expected cost $q\T y(\mu)$ under each of them, so we compare
\begin{align*}
\rho_r(\Xi,\mu)&=\sup_{P\in\cP(\Xi,\mu)}\E_P\dot V_r(\xi),\\
\rho^{\mathrm{aff}}_r(\Xi,\mu)&=\inf\{q\T y(\mu) \mid y\text{ affine},\ By\ge r\text{ on }\Xi\},
\end{align*}
where $\rho^{\mathrm{aff}}_r(\Xi,\mu)\ge\rho_r(\Xi,\mu)$, and $\rho^{\mathrm{aff}}_r(\Xi,\mu)=+\infty$ if no affine rule is feasible on $\Xi$.

\begin{theorem}\label{thm:ms}
Let $B\in\R^{m\times n}$ and $q\in\R^n$ with $D\neq\emptyset$, and let $\Xi\subset\R^d$ be a compact convex set.
Then $\rho^{\mathrm{aff}}_r(\Xi,\mu)=\rho_r(\Xi,\mu)$ for every $\mu\in\Xi$ and every affine $r$ with $\dot V_r$ finite on $\Xi$ if and only if $\Xi$ is a simplex or $\persp(D)$ is simplicial.
In that case the infimum is attained if $\mu\in\relint\Xi$ or $\Xi$ is a polytope.
If neither holds, some affine $r$ with $\dot V_r$ finite on $\Xi$ and some $\mu\in\relint\Xi$ satisfy $\rho^{\mathrm{aff}}_r(\Xi,\mu)>\rho_r(\Xi,\mu)$.
\end{theorem}

The finiteness of $\dot V_r$ excludes a trivial gap, since if $\dot V_r=+\infty$ somewhere on $\Xi$, no affine rule is feasible, while $\rho_r(\Xi,\mu)$ is finite at an extreme point $\mu$ where $\dot V_r$ is finite, if such an extreme point exists.
In \cref{ex:square}, for the laws on $C$ with mean $(\frac12,\frac12)$, the worst-case expected cost is $1$ and the best affine one is $2$.

\paragraph{Consequences and limits}
If $\persp(D)$ is simplicial, the affinely adjustable counterpart is exact for every compact convex uncertainty set and affine right-hand side.
For bounded $D$, $\dot V_r(\xi)=\max_k(\lambda^k)\T r(\xi)$ is then a maximum over affinely independent vertices, as when one variable $y$ with cost $1$ is bounded below by affine functions $r_k(\xi)$.
Simpliciality is lost as soon as the recourse splits into two such components, since $D$ is then a product of two simplices with at least two vertices each (see \cref{ex:l1} and \cref{rem:restricted}(a)).
When $D$ is bounded, which amounts to complete recourse, a constant rule is feasible on $C$, so the gaps of \cref{thm:main,thm:fixed} are finite cost gaps.
When $D$ is unbounded, a gap can also mean that no affine rule is feasible although $\dot V_r$ is finite on $C$.
Whether $\persp(D)$ is simplicial can be tested with polynomially many linear programs, without enumerating vertices.
A pointed polyhedral cone is simplicial if and only if it has as many facets as its dimension, both counted in its linear span.
The facets of $\persp(D)$ are among its intersections with the hyperplanes $t=0$ and $w_i=0$, and linear programs give the dimension of the cone and of each of these intersections, and decide which of them coincide.

For a given two-stage problem, the right-hand sides $h(\xi)-A(\xi)x$, $x\in X$, form a subfamily of the affine ones.
When $C$ is not a simplex and $\persp(D)$ is not simplicial, \cref{thm:fixed} shows that exactness cannot be deduced from $B$, $q$ and $C$ alone, and then depends on $c$, $h$, $A$ and $X$.
A positive result in this case must restrict the right-hand sides or lift the uncertainty set, as \citet{ArdestaniJaafariDelage2016} do for sums of piecewise linear functions, which gives exact reformulations of a multi-item newsvendor problem with a budgeted uncertainty set.
Unlike for stochastic programs, where the normal-fan cells of $D$ decide the exactness of partition-based bounds \citep[Thm.~3]{ForcierLeclere2022}, neither a canonical partition nor the normal-fan data decide the exactness of affine rules (see \S\S\appref{app:partitions}{A.6}--\appref{app:normalfan}{A.7}).

The characterization of \cref{thm:ms} does not extend to other ambiguity sets, since the expected cost of an affine rule depends only on the mean, and it fails even when $D$ and $\Xi$ are both simplices (see \cref{rem:specific}).

\paragraph{Proof approach}
Affine rules are exact on $C$ for every right-hand side if and only if every configuration on $C$ is a (limit of) mixtures (see \cref{prop:dict}(c)).
Encoded as matrices, configurations form a slice of the maximal tensor product of the perspective cones of $D$ and $C$, and mixtures and their limits form the same slice of the minimal one (see \cref{sec:dict}).
Exactness for every right-hand side on $C$ is therefore the equality of the two products, called nuclearity, which is symmetric in $C$ and $D$.
The two products coincide when one of the cones is simplicial, that is, when $\persp(D)$ is simplicial or $C$ is a simplex, and results on tensor products of cones show that they differ otherwise, which gives \cref{thm:fixed}.
\Cref{sec:model} proves the duality between affine rules and configurations, \cref{sec:cones} derives the conic reformulation and proves \cref{thm:main,thm:fixed,thm:sign}, and \cref{sec:ms} proves \cref{thm:ms} through affine majorants.

\paragraph{Related work}
In robust optimization, to our knowledge, only sufficient conditions for the exactness of affine rules were known.
The necessity results, the square test and the mean-support characterization are new in this setting.
For polytope uncertainty sets, sufficiency of a simplicial $\persp(D)$ follows from the dualization of \citet{BertsimasDeRuiter2016} combined with the interpolation argument of \citet[Thm.~1]{BertsimasGoyal2012}, whose setting is a simplex uncertainty set, and \citet{ElHousniGoyal2017} state it for covering problems.
We discuss these results in \S\appref{app:covering}{A.5}, which also shows that in the covering setting a simplex dual set makes static rules exact.
For necessity, \citet[Sect.~3]{BertsimasGoyal2012} show by example that affine rules can fail on sets with a few more vertices than a simplex, and suggest that simplices are the only exact uncertainty sets.
\Cref{thm:fixed} confirms this when all right-hand sides vary and $\persp(D)$ is not simplicial.
In the model of \citet{Chen2026SSRN}, affine rules have a gap on a set with one vertex more than a simplex, in every dimension at least two.
Other works certify optimality instance by instance, by bounding the adaptive value from below with linear decision rules on a dual problem \citep{KuhnWiesemannGeorghiou2011}, by conditions for optimality scenario by scenario, which are minimal but not necessary \citep{GeorghiouTsoukalasWiesemann2026}, or by an a posteriori test based on the extreme points of the dual set \citep{QiYang2026}.
On the coincidence of static and adjustable solutions, see \citet{BertsimasGoyalLu2015}, \citet{MarandiDenHertog2018} and \citet{WeiZhang2024}.

The proofs combine two known tools, a duality for affine rules and the theory of tensor products of cones.
For bounded $D$ and $q\neq0$, \cref{thm:fixed} can be assembled from them.
The general case (unbounded $D$, $q=0$, infinite values, no recourse assumptions, uncertainty sets that are not polytopes), the explicit witnesses of inexactness and the extension to mean-support ambiguity require the arguments of \cref{sec:cones,sec:ms}.
The duality is, in substance, the linearized robust counterpart of \citet[Prop.~2]{ArdestaniJaafariDelage2021} (see \cref{prop:strong}).
In the language of cones, affine rules replace the minimal tensor product of two cones by the maximal one (see \cref{prop:dict}), and \citet[Sects.~2.3.1 and~6.2]{ZeissKossmannSchwonnekPlavala2026arXiv} make the same identification, at the first level of their hierarchy, for the optimization of a separately affine function over a product of two convex bodies.
Necessity then rests on the question of when the minimal and maximal tensor products of two cones coincide, which they do when one of the cones is simplicial.
\citet{NamiokaPhelps1969} proved the converse when one cone is the cone over a square, which gives the square test, and \citet{Barker1981} conjectured it for every pair of cones.
\citet[Thm.~A]{AubrunLamiPalazuelosPlavala2021} proved the conjecture.

\section{Affine-rule duality}\label{sec:model}

This section proves the duality sketched in the introduction.
\Cref{lem:weak} is the bound of the introduction, and \cref{prop:strong} gives the converse, namely that $\Vaff_r(C)$ is the supremum of the values of configurations on $C$.

Since $D$ is a nonempty polyhedron contained in $\R^m_+$, it contains no line, so it has vertices $\lambda^1,\dots,\lambda^K$ ($K\ge1$), and the extreme rays of $\rec D$ are spanned by $\eta^1,\dots,\eta^L$ ($L\ge0$).
With the convention $\cone\emptyset=\{0\}$, we have $D=\conv\{\lambda^k \mid k\in[K]\}+\cone\{\eta^l \mid l\in[L]\}$ and $\rec D=\{\eta\ge0 \mid B\T\eta=0\}=\cone\{\eta^l \mid l\in[L]\}$.
By LP duality, $\dot V_r(\xi)=\sup_{\lambda\in D}r(\xi)\T\lambda$.
Moreover, $\dot V_r(\xi)<\infty$ if and only if $r(\xi)\T\eta^l\le0$ for all $l\in[L]$, and then $\dot V_r(\xi)=\max_{k\in[K]}r(\xi)\T\lambda^k$.
So on a compact set $C$, either $\dot V_r$ is finite and continuous or it takes the value $+\infty$, and the maximum in~\eqref{eq:V} is attained, possibly with the value $+\infty$.
We write $\supp\lambda=\{i \mid \lambda_i>0\}$, $\lin D=\spn(D-D)$ and $\dim D=\dim\lin D$.

Let $C$ be a compact convex set.
A \emph{configuration} on $C$ is a triple $(\lambda,(\zeta_i)_{i\in\supp\lambda},\bar\xi)$ with $\lambda\in D$, $\zeta_i\in C$, $\bar\xi\in C$ and
\begin{equation}\label{eq:coupling}
\textstyle\sum_{i\in\supp\lambda}\lambda_iB_i\T\zeta_i\T=q\bar\xi\T\in\R^{n\times d},
\end{equation}
which is~\eqref{eq:config} in matrix form.
Its \emph{value} is $\sum_{i\in\supp\lambda}\lambda_ir_i(\zeta_i)$.
Since $B\T\lambda=q$, \eqref{eq:coupling} can also be written $\sum_i\lambda_iB_i\T(\zeta_i-\bar\xi)\T=0$, a form convenient for checking examples row by row.

\begin{lemma}[weak duality, pointwise at $\bar\xi$]\label{lem:weak}
If $y(\xi)=y_0+Y\xi$ satisfies $By(\xi)\ge r(\xi)$ on $C$ and $(\lambda,\zeta,\bar\xi)$ is a configuration on $C$, then $\sum_i\lambda_ir_i(\zeta_i)\le q\T y(\bar\xi)$.
Hence every configuration value is at most $\Vaff_r(C)$.
\end{lemma}

\begin{proof}
This is the chain~\eqref{eq:weak} of the introduction, which uses only $\lambda\in D$, \eqref{eq:coupling} and the feasibility of $y$ at each $\zeta_i\in C$.
\end{proof}

\begin{proposition}[strong duality]\label{prop:strong}
For every compact convex set $C$, $\Vaff_r(C)$ equals the supremum of the values of configurations on $C$.
Both are $+\infty$ when no affine rule is feasible on $C$.
When they are finite, the infimum in~\eqref{eq:Vaff} is attained, and so is the supremum if $C$ is a polytope or $D$ is bounded.
\end{proposition}

For a polytope $C$, the proof (see \S\appref{app:strong}{A.1}) writes $\Vaff_r(C)$ as a finite LP over the vertices of $C$ and takes its dual.
This dual is always feasible, and a change of variables maps its feasible points onto configurations.
A general $C$ is approximated from inside by polytopes.
Once the rows whose dual weight vanishes on $D$ are removed, the rules of bounded cost that are feasible on these polytopes form, up to directions that change neither $By$ nor the cost, a decreasing family of compact sets, and a common point is an optimal rule on $C$.
For a polytope $C$, under relatively complete recourse and a boundedness assumption on the recourse problem, this is \citet[Prop.~2]{ArdestaniJaafariDelage2021}, and the columns $\lambda_i\zeta_i$ of their matrix variable give a configuration.

\section{Characterization of exactness through conic factorization}\label{sec:cones}

This section proves \cref{thm:main,thm:fixed,thm:sign}, following the outline given in the introduction.
We first set up the conic reformulation (see \cref{sec:dict}).
Sufficiency then follows from a factorization lemma, and necessity from the case of the square and a result on tensor products of cones.

\subsection{Conic reformulation}\label{sec:dict}

We first describe both perspective cones by their generators.

\begin{lemma}[perspective cone]\label{lem:hom}
\textup{(a)} We have $\persp(D)=\cone\{(\lambda^k,1),(\eta^l,0) \mid k\in[K],\ l\in[L]\}$.
This cone is pointed, its extreme rays are the $K+L$ pairwise distinct rays spanned by these generators, and $\dim\persp(D)=\dim D+1$.

\textup{(b)} $\persp(D)$ is simplicial if and only if $K+L=\dim D+1$.
If $D$ is bounded, this holds if and only if $D$ is a simplex.
It always holds if $\dim D\le1$.
\end{lemma}

The proof is in \S\appref{app:hom}{A.2}.
Likewise, for a compact convex set $C$, the perspective cone is $\persp(C)=\operatorname{cl}\{(s,s\xi) \mid s>0,\ \xi\in C\}=\{(s,s\xi) \mid s\ge0,\ \xi\in C\}\subset\R^{1+d}$, since $C$ is bounded.
It is closed, convex and pointed, and polyhedral if and only if $C$ is a polytope.
As for $D$ in \cref{lem:hom}, its extreme rays are spanned by the vectors $(1,v)$ with $v$ an extreme point of $C$, and it is simplicial if and only if $C$ is a simplex.
The perspective coordinate comes first here and last in $\persp(D)$, matching the columns and the rows of the matrices below.

For a cone $\Gamma$ in a Euclidean space, we write $\Gamma^{\oplus}=\{\varphi \mid \varphi\T g\ge0\ \forall g\in\Gamma\}$ for its dual cone.
We identify an affine function $\varphi$ on $\R^d$ with its coefficient vector in $\R^{1+d}$, so that $\varphi(\xi)=\varphi\T(1,\xi)$.
Then $\persp(C)^{\oplus}$ is the cone of affine functions that are nonnegative on $C$.

We encode a configuration $(\lambda,\zeta,\bar\xi)$ on $C$ by the $(m+1)\times(1+d)$ matrix $\Zh$ with rows $\lambda_i(1,\zeta_i\T)$, $i\le m$ (zero if $\lambda_i=0$), and last row $(1,\bar\xi\T)$.
For every affine $\varphi$, by $B\T\lambda=q$ and~\eqref{eq:coupling},
\begin{gather*}
\Zh\varphi=\bigl(\lambda_1\varphi(\zeta_1),\dots,\lambda_m\varphi(\zeta_m),\varphi(\bar\xi)\bigr),\\
\textstyle\sum_i\lambda_i\varphi(\zeta_i)B_i\T=\varphi(\bar\xi)\,q,
\end{gather*}
so $\Zh\varphi\in\persp(D)$ whenever $\varphi\ge0$ on $C$.
A single-scenario configuration $(\lambda,\bar\xi)$ gives the rank-one matrix $(\lambda,1)(1,\bar\xi\T)$, the product of $(\lambda,1)\in\persp(D)$ and $(1,\bar\xi)\in\persp(C)$, and a mixture gives a convex combination of such matrices.
This leads to two cones of matrices $\Zh=\stackmat{Z}{b\T}$, with $Z\in\R^{m\times(1+d)}$ and $b=(b_0,\dots,b_d)$.
The space of these matrices is $\R^{m+1}\otimes\R^{1+d}\cong\R^{(m+1)\times(1+d)}$, whose first factor contains $\persp(D)$.
The two cones are the minimal and the maximal tensor products of $\persp(D)$ and $\persp(C)$:
\begin{align*}
\Kmin:={}&\persp(D)\otmin\persp(C)\\
={}&\cone\{gu\T \mid g\in\persp(D),\ u\in\persp(C)\},\\
\Kmax:={}&\persp(D)\otmax\persp(C)\\
={}&\{\Zh \mid \Zh\varphi\in\persp(D)\ \forall\varphi\in\persp(C)^{\oplus}\}.
\end{align*}
For $g\in\persp(D)$, $u\in\persp(C)$ and $\varphi\in\persp(C)^{\oplus}$, we have $(gu\T)\varphi=(u\T\varphi)g\in\persp(D)$ since $u\T\varphi\ge0$, so the convex cone $\Kmax$ contains every generator of $\Kmin$, and $\Kmin\subseteq\Kmax$.
Concretely, $\Zh\in\Kmax$ if and only if every row of $\Zh$ lies in $\persp(C)$ and $B\T Z=qb\T$ (see \cref{prop:dict}(a)).
So $\Kmax$ is described by constraints on $\Zh$, whereas $\Kmin$ is described by generators.
The pair $(\persp(D),\persp(C))$ is \emph{nuclear} if $\Kmin=\Kmax$.
For $\Zh=\stackmat{Z}{b\T}$ let $\ell_r(\Zh)=\langle[r_0\ R],Z\rangle$, the value of the configuration that $\Zh$ encodes (see \cref{prop:dict}(a)).

By \cref{lem:hom}(a) and the description of $\persp(C)$ above, $\Kmin$ is generated by the matrices $g_ku\T$ and $h_lu\T$, where $g_k=(\lambda^k,1)$, $h_l=(\eta^l,0)$ and $u=(1,\xi)$ with $\xi\in C$ (the vertices of $C$ suffice when $C$ is a polytope).
The former are single-scenario configurations, and the latter, which carry a recession direction, turn a mixture into a limit of mixtures when added to it (see \S\appref{app:dict}{A.3}).
So the elements of $\Kmin$ with $b_0=1$ are the mixtures~\eqref{eq:mixture} and, when $D$ is unbounded, their limits.
The next proposition expresses both worst-case values through the two products.

\begin{proposition}[conic reformulation]\label{prop:dict}
Let $C$ be a compact convex set.
\begin{enumerate}
\item[(a)] $\Zh\in\Kmax$ if and only if every row of $\Zh$ lies in $\persp(C)$ and $B\T Z=qb\T$.
The columns of every $\Zh\in\Kmax$ lie in $\spn\persp(D)$.
The elements of $\Kmax$ with $b_0=1$ are exactly the matrices with rows $Z_i=\lambda_i(1,\zeta_i\T)$ and $b=(1,\bar\xi\T)$ for a configuration $(\lambda,\zeta,\bar\xi)$ on $C$.
Then $\ell_r(\Zh)$ is the configuration value.
\item[(b)] $\Vaff_r(C)=\sup\{\ell_r(\Zh) \mid \Zh\in\Kmax,\ b_0=1\}$ and $\Vad_r(C)=\sup\{\ell_r(\Zh) \mid \Zh\in\Kmin,\ b_0=1\}$.
\item[(c)] $\Vaff_r(C)=\Vad_r(C)$ for every affine $r$ if and only if $\Kmin=\Kmax$.
Otherwise some configuration on $C$ has its matrix outside $\Kmin$, and for every such configuration some affine $r$ gives it a positive value while $\Vad_r(C)\le0$.
In particular $\dot V_r$ is finite on $C$ and $\Vad_r(C)\le0<\Vaff_r(C)$.
If $q=0$, then also $\Vaff_r(C)=+\infty$.
\end{enumerate}
\end{proposition}

The proof is in \S\appref{app:dict}{A.3}.
It separates the matrix of a configuration from $\Kmin$, and the coupling $B\T Z=qb\T$ turns the separating functional into some $\ell_r$, which is where every coefficient of $[r_0\ R]$ is needed.

By~(c), exactness for every right-hand side on $C$ amounts to nuclearity of the pair $(\persp(D),\persp(C))$, and \cref{thm:main,thm:fixed} become statements about which pairs of cones are nuclear.

\subsection{Sufficiency, and necessity on the square}\label{sec:factor}

\begin{lemma}[factorization]\label{lem:factor}
If $\persp(C)$ or $\persp(D)$ is simplicial, then $\Kmin=\Kmax$.
\end{lemma}

\begin{proof}
Let $\Zh\in\Kmax$, so that its rows lie in $\persp(C)$ and its columns in $\spn\persp(D)$ (see \cref{prop:dict}(a)).

Suppose first that $\persp(D)$ is simplicial, with generators $g_a$, $a\in A$, a basis of $\spn\persp(D)$.
As $\persp(D)$ is a subspace intersected with $\R^{m+1}_+$, the facet $\cone\{g_{a'} \mid a'\neq a\}$ opposite $g_a$ lies in a coordinate hyperplane $\{x_{i_a}=0\}$ that does not contain $g_a$.
So $(g_a)_{i_a}>0$ and $(g_{a'})_{i_a}=0$ for $a'\neq a$.
Each column of $\Zh$ is a linear combination of the $g_a$, and its coordinate $i_a$ is $(g_a)_{i_a}$ times the coefficient on $g_a$.
Hence $\Zh=\sum_ag_au_a\T$, where $u_a=\Zh\T e_{i_a}/(g_a)_{i_a}$ is a positive multiple of row $i_a$ of $\Zh$, so $u_a\in\persp(C)$ and $\Zh\in\Kmin$.

If instead $C=\conv\{v_1,\dots,v_N\}$ is a simplex, let $\varphi'_j\in\persp(C)^{\oplus}$ be its barycentric coordinates, extended to affine functions, so that $\varphi'_j(v_k)=\delta_{jk}$.
Every row $\rho$ of $\Zh$ is a combination $\sum_kc_k(1,v_k)$, and applying $\varphi'_j$ gives $c_j=\rho\T\varphi'_j$.
Hence $\Zh=\sum_j(\Zh\varphi'_j)(1,v_j\T)$, with $\Zh\varphi'_j\in\persp(D)$ by definition of $\Kmax$.
\end{proof}

This proves the claim of the introduction for a simplicial $\persp(D)$, since, for a configuration $(\lambda,\zeta,\bar\xi)$, a vertex $g_a=(\lambda^k,1)$ with own row $i_a\le m$ gets $u_a=(\lambda_{i_a}/\lambda^k_{i_a})(1,\zeta_{i_a}\T)$, a vertex whose own row is the bottom row gets $u_a=b=(1,\bar\xi\T)$, and the generators $(\eta^l,0)$ contribute limits of mixtures (see \cref{sec:dict}).

The case of a simplex $C$ is the interpolation argument of \citet[Thm.~1]{BertsimasGoyal2012}.

\begin{lemma}[the square witness]\label{lem:square}
Let $C=[0,1]^2$.
If $\persp(D)$ is not simplicial, then $\Kmin\neq\Kmax$.
\end{lemma}

\cref{lem:square} is the square case of \citet[Thm.~2.2(d)]{NamiokaPhelps1969}.
Its proof, which follows that of their Theorem~1.4, is in \S\appref{app:cones}{A.4}, and we sketch it.

\begin{proof}[Sketch of proof]
Write $\Gamma=\persp(D)$ and assume $\Kmin=\Kmax$.
The facet inequalities $\varphi_1,\dots,\varphi_4$ of the square, homogenized, satisfy the single relation $\varphi_1+\varphi_3=\varphi_2+\varphi_4$.
So $\Zh\mapsto(\Zh\varphi_a)_{a\le4}$ identifies $\Kmax$ with the quadruples $x\in\Gamma^4$ such that $x_1+x_3=x_2+x_4$, and $\Kmin$ with those for which this relation has a $2\times2$ refinement in $\Gamma$, that is, a $2\times2$ array in $\Gamma$ with row sums $x_1,x_3$ and column sums $x_2,x_4$.
An induction then refines every relation $\sum_{i\le I}a_i=\sum_{j\le J}b_j$ in $\Gamma$ (see \S\appref{app:cones}{A.4}).
Applied to a linear dependence $\sum_{e\in P}\alpha_eg_e=\sum_{e\in Q}\beta_eg_e$ among the generators of the extreme rays of $\Gamma$, with $P$ and $Q$ disjoint and positive coefficients, it gives entries that each lie on two distinct extreme rays, since a summand of a point of an extreme ray lies on that ray, so they vanish, and so do the row sums, a contradiction.
\end{proof}

\subsection{Proofs of \texorpdfstring{\cref{thm:main,thm:fixed,thm:sign}}{Theorems~\ref{thm:main}, \ref{thm:fixed} and~\ref{thm:sign}}}\label{sec:proofs}

\Cref{thm:main,thm:fixed} now follow from \cref{prop:dict}(c), which reduces them to the equality $\Kmin=\Kmax$, from the two lemmas above and, for the necessity part of \cref{thm:fixed}, from \citet[Thm.~A]{AubrunLamiPalazuelosPlavala2021}.

\begin{proof}[Proof of \cref{thm:main}]
(i)$\Rightarrow$(ii) is trivial, and (iii)$\Rightarrow$(i) follows from \cref{lem:factor} and \cref{prop:dict}(c).
If (iii) fails, \cref{lem:square} and \cref{prop:dict}(c) give the stated $r$ for $C=[0,1]^2$, so (ii) fails.
The perspective cone of any convex quadrilateral in $\R^2$ is linearly isomorphic to that of the square (see \apprefc{lem:quad}{Lemma~S3}), which gives the equivalence stated in parentheses in~(ii).
The equivalence in (iii) is \cref{lem:hom}(b).
\end{proof}

\begin{proof}[Proof of \cref{thm:fixed}]
The ``if'' part follows from \cref{lem:factor} and \cref{prop:dict}(c).
For the converse, restricting both cones to their spans changes neither product (see \S\appref{app:cones}{A.4}).
By \citet[Thm.~A]{AubrunLamiPalazuelosPlavala2021}, if a pair of cones that are proper in their spans is nuclear, one of them is simplicial.
\cref{prop:dict}(c) then gives the gap.
When $C$ is a polytope with a quadrilateral two-dimensional face, \cref{lem:square} and a face argument give a self-contained proof (see \apprefc{prop:face}{Proposition~S4}).
\end{proof}

\begin{proof}[Proof of \cref{thm:sign}]
The dual set is $D=\{(w,v)\ge0 \mid H\T w+v=q\}$, and deleting the coordinates $v$ of the sign rows maps it linearly and bijectively onto $\mathcal W$.
So $\persp(D)$ is simplicial if and only if $\persp(\mathcal W)$ is, and $\persp(\mathcal W)$ is the cone obtained from $\persp(D)$ by deleting these coordinates.
Sufficiency is then \apprefc{prop:zerorhs}{Proposition~S5}, and necessity is \apprefc{prop:covnec}{Proposition~S7}.
Necessity does not follow from \cref{thm:main}, since the right-hand side built in \cref{prop:dict}(c) may perturb the sign rows.
\apprefc{prop:covnec}{Proposition~S7} instead places the witness built from $D$ alone (see \S\appref{app:cones}{A.4}) at the vertex $0$ of $\mathcal W$, where the sign rows keep the right-hand side $0$, and uses polytopes built from slight enlargements of $\persp(\mathcal W)$, as this vertex lies on the boundary of $\mathcal W$.
\end{proof}

\subsection{Scope, examples and complements}\label{sec:scope}

\cref{thm:main,thm:fixed} are statements about a given representation $(B,q)$ and about all affine right-hand sides.
We illustrate the role of each, and end with a complement on the proofs.

The same function $\dot V_r$ can have representations $(B,q)$ with different dual sets, one universally exact and one not.
The next example shows this, and also that the gap can grow linearly with the dimension.

\begin{example}[the $\ell_1$ ball]\label{ex:l1}
Take the rows $y_i\ge\xi_i$ and $y_i\ge-\xi_i$ ($i\le d$) and $q=\one$, so that $\dot V_r(\xi)=\|\xi\|_1$ and $D=\{\lambda\ge0 \mid \lambda_{i+}+\lambda_{i-}=1\}$ is a cube.
For $C=\conv\{\pm e_i\}$, we have $\Vad_r(C)=1$.
A feasible affine rule satisfies $y_{0,i}\pm Y_{ii}\ge1$, so its cost at $0$ is at least $d$, and the static rule $y\equiv\one$ costs $d$.
Hence $\Vaff_r(C)=d$, and the ratio $\Vaff_r(C)/\Vad_r(C)$ equals $d$.
For $d=2$, this is \cref{ex:square} after the change of variables $\xi\mapsto(\xi_1+\xi_2-1,\xi_1-\xi_2)$, which maps $[0,1]^2$ onto $C$.
This function can also be written with one variable $y$, the $2^d$ rows $y\ge s\T\xi$ ($s\in\{\pm1\}^d$) and $q=1$.
Then $D$ is a simplex, and indeed $\Vaff_r(C)=\Vad_r(C)=1$ on the cross-polytope $C$, since the constant rule $y\equiv1$ is feasible on $C$.
With the first representation, affine rules are exact on the box $[-1,1]^d$, where $\Vaff_r=\Vad_r=d$.
On the Euclidean unit ball, which contains the cross-polytope $C$ and on which $y\equiv\one$ is still feasible, the first representation gives $\Vaff_r=d$ and $\Vad_r=\sqrt d$.
\end{example}

The next remark shows that, if some right-hand sides are fixed, necessity can fail, and another sufficient condition appears.

\begin{remark}[restricted right-hand-side families]\label{rem:restricted}
(a)~\emph{Necessity can fail.}
Condition~(iii) of \cref{thm:main} is a property of the matrix data tested against all right-hand sides (the separation in \cref{prop:dict}(c) uses all entries of $[r_0\ R]$).
If some rows have a fixed right-hand side, or the uncertainty enters only a block of rows, necessity can fail.
For example, take $y=(u,v)\in\R^2$, the rows $u\ge a_j\T\xi+b_j$ ($j\le m_1$) and $v\ge c_l$ ($l\le m_2$) with fixed constants $c_l$, and the cost $u+v$.
Then $\dot V_r(\xi)=\max_j(a_j\T\xi+b_j)+\max_lc_l$, and $D=\Delta_{m_1}\times\Delta_{m_2}$, where $\Delta_{m_1}$ and $\Delta_{m_2}$ are simplices with $m_1$ and $m_2$ vertices, so $D$ is not a simplex if $m_1,m_2\ge2$.
Yet affine rules are exact on every compact convex set (apply \cref{thm:main} to the first block, whose dual set is $\Delta_{m_1}$, and take $v\equiv\max_lc_l$).

(b)~\emph{Rows with a zero right-hand side.}
Let $F$ be a set of rows whose right-hand side is identically zero, such as sign constraints, and $\pi_U$ the map that deletes their coordinates.
If $\pi_U\persp(D)$ is simplicial, then $\Vaff_r(C)=\Vad_r(C)$ for every compact convex set $C$ and every affine $r$ with $r_F\equiv0$ (see \apprefc{prop:zerorhs}{Proposition~S5}).
This condition and condition~(iii) of \cref{thm:main} are both sufficient for such $r$, and neither implies the other (see \S\appref{app:covering}{A.5}).
For sign constraints with nonnegative costs, both are also necessary (see \cref{thm:sign}).
\end{remark}

Adding rows, such as sign constraints, changes $D$, and can also change $\dot V_r$ when the new rows are not redundant on $C$.
In the next example, $D$ is a segment and an explicit affine rule is exact, but adding sign constraints destroys exactness.

\begin{example}[local and system-wide requirements]\label{ex:segment}
Let $q\in\R^n$, $q>0$, $y\in\R^n$ free, and take the rows $y_i\ge r_i(\xi)$ ($i\le n$) and $\sum_iy_i\ge r_{n+1}(\xi)$.
Then $D=\{(q-\sigma\one,\sigma) \mid 0\le\sigma\le\min_iq_i\}$ is a segment, and
\[
\textstyle \dot V_r=\sum_iq_ir_i+q_{\min}\bigl(r_{n+1}-\sum_ir_i\bigr)^+,\qquad q_{\min}=\min_iq_i.
\]
By \cref{thm:main}, affine rules are exact on every compact convex set $C$, and an exact rule is explicit.
With $\bar V=\max_C\dot V_r$ and $i^*\in\arg\min_iq_i$, the rule $y_i=r_i$ for $i\neq i^*$ and $y_{i^*}=r_{i^*}+(\bar V-\sum_jq_jr_j)/q_{i^*}$ is feasible and costs $\bar V$ everywhere.
Static rules are not exact in general.
For $n=2$, $q=\one$, $r_i=\xi_i$, $r_3\equiv0$ and $C=\conv\{e_1,e_2\}$, we have $\bar V=1$, but a static rule needs $y_1,y_2\ge1$.

Adding the sign rows $y\ge0$ changes $D$ (for $n=2$ and $q=\one$, into a square pyramid), and exactness can fail.
For $n=3$, $q=\one$, $r_i=\xi_i$, $r_4\equiv-1$ and $C=\conv\{\pm e_i\}\subset\R^3$, the row $\sum_iy_i\ge r_4$ is inactive on $C$.
Without sign rows, $\dot V_r=\sum_i\xi_i$ is affine, and affine rules are trivially exact.
With them, $\dot V_r=\sum_i\xi_i^+$, and $\Vad_r(C)=1<\Vaff_r(C)=3/2$ (see \S\appref{app:cert}{A.8}).
\end{example}

We end with a complement on the proofs, the case $q=0$.

\begin{remark}[the case $q=0$]\label{rem:dim}
If $q=0$, then $D$ is a pointed cone and every affine rule costs $0$, so $\Vaff_r(C)$ and $\Vad_r(C)$ lie in $\{0,+\infty\}$, and any gap is infinite.
Then the relevant pair is $(D,\persp(C))$ (see \S\appref{app:dict}{A.3}).
For instance, take $n=1$, $q=0$, $B=(1,1,-1,-1)\T$ and $r=(a_1,a_2,-b_1,-b_2)$, so that the rows read $a_1(\xi)\le y$, $a_2(\xi)\le y$, $y\le b_1(\xi)$, $y\le b_2(\xi)$.
Then $D$ is a cone over a square, and \cref{thm:fixed} says that an affine $y$ with $\max(a_1,a_2)\le y\le\min(b_1,b_2)$ on $C$ exists for all affine $a_i,b_i$ satisfying this sandwich pointwise if and only if $C$ is a simplex.
On $[0,1]^2$, $a_{1,2}=\pm(\xi_1+\xi_2-1)$ and $b_{1,2}=1\pm(\xi_1-\xi_2)$ satisfy it pointwise, since this is the inequality $\dot V_r\le1$ of \cref{ex:square}.
Yet an affine $y$ would have to take the values $1,0,1,0$ at $(0,0),(1,0),(1,1),(0,1)$, which no affine function does.
\end{remark}

\section{Mean-support ambiguity sets}\label{sec:ms}

We prove \cref{thm:ms} by relating it to the robust results.
When $\dot V_r$ is finite on $\Xi$, it is the maximum of the affine functions $r(\xi)\T\lambda^k$, $k\in[K]$, hence convex and continuous on $\Xi$.
By \cref{lem:moment}, $\rho_r(\Xi,\mu)$ is the infimum of $\tau(\mu)$ over the affine majorants $\tau$ of $\dot V_r$ on $\Xi$, and an affine rule's expected cost is its cost at $\mu$.
Thus exactness at $\mu$ follows if every such $\tau$ admits a feasible affine rule with cost at most $\tau$ on $\Xi$.
Finding such a rule is a robust problem with an affine level in place of the constant $\Vad_r(\Xi)$, solved by \cref{cor:tau} when $\Xi$ is a simplex or $\persp(D)$ is simplicial.
Conversely, weak duality (\cref{lem:weak}) holds pointwise at the point $\bar\xi$ of a configuration, so a robust gap certified by a configuration $(\lambda,\zeta,\mu^*)$ is a mean-support gap at $\mu^*$.

\begin{lemma}[moment duality]\label{lem:moment}
Let $\Xi$ be a compact convex set, $\mu\in\Xi$, and $f:\Xi\to\R$ convex and continuous.
Then
\[
\textstyle\sup_{P\in\cP(\Xi,\mu)}\E_Pf=\inf\{\tau(\mu) \mid \tau\text{ affine},\ \tau\ge f\text{ on }\Xi\},
\]
and the infimum is attained if $\mu\in\relint\Xi$ or $\Xi$ is a polytope.
If $\Xi=\conv\{v_1,\dots,v_N\}$, both sides equal
\[
\textstyle\max_{\alpha\ge0}\bigl\{\sum_j\alpha_jf(v_j) \bigm| \sum_j\alpha_j(1,v_j)=(1,\mu)\bigr\}.
\]
\end{lemma}

The proof is in \S\appref{app:moment}{A.9}.

The LP is the bound of \citet{GassmannZiemba1986}.
For moment duality in general, see \citet[Thm.~4.5]{KuhnShafieeWiesemann2025}.
For a polytope $\Xi$, the primal-dual pair of \cref{lem:moment} is \citet[eqs.~(6.1a)--(6.1b)]{KuhnShafieeWiesemann2025}.

\begin{corollary}[affine majorants]\label{cor:tau}
Let $C$ be a compact convex set, and suppose that $C$ is a simplex or $\persp(D)$ is simplicial.
Let $\dot V_r$ be finite on $C$, and let $\tau$ be affine with $\tau\ge \dot V_r$ on $C$.
Then some affine $y$ satisfies $By(\xi)\ge r(\xi)$ and $q\T y(\xi)\le\tau(\xi)$ for all $\xi\in C$.
\end{corollary}

\begin{proof}
If $q=0$, then $\dot V_r=0\le\tau$ on $C$, and \cref{thm:fixed} gives $\Vaff_r(C)=\Vad_r(C)=0$, so \cref{prop:strong} gives a feasible affine rule, of cost $0$.
If $q\neq0$, pick $y^\circ$ with $q\T y^\circ=1$, and let $r'=r-\tau\,By^\circ$, which is affine.
For each $\xi$, the substitution $y=y'+\tau(\xi)y^\circ$ maps the solutions of $By'\ge r'(\xi)$ onto those of $By\ge r(\xi)$, and $q\T y=q\T y'+\tau(\xi)$, so $\dot V_{r'}=\dot V_r-\tau\le0$ on $C$.
By \cref{thm:fixed}, $\Vaff_{r'}(C)=\Vad_{r'}(C)\le0$, and, as the infimum in~\eqref{eq:Vaff} is attained (see \cref{prop:strong}), some affine $y'$ satisfies $By'\ge r'$ and $q\T y'\le0$ on $C$.
Then $y=y'+\tau y^\circ$ is affine, $By=By'+\tau By^\circ\ge r$ and $q\T y=q\T y'+\tau\le\tau$ on $C$.
\end{proof}

\begin{proof}[Proof of \cref{thm:ms}]
\emph{Sufficiency.}
Suppose that $\Xi$ is a simplex or $\persp(D)$ is simplicial.
Let $\tau$ be an affine majorant of $\dot V_r$ on $\Xi$.
\cref{cor:tau} gives a feasible affine $y$ with $q\T y\le\tau$ on $\Xi$, so $\rho^{\mathrm{aff}}_r\le q\T y(\mu)\le\tau(\mu)$.
Taking the infimum over $\tau$, \cref{lem:moment} gives $\rho^{\mathrm{aff}}_r\le\rho_r\le\rho^{\mathrm{aff}}_r$.
If $\mu\in\relint\Xi$ or $\Xi$ is a polytope, some $\tau$ has $\tau(\mu)=\rho_r$, and the corresponding $y$ attains the infimum.

\emph{Necessity.}
Suppose that $\Xi$ is not a simplex and $\persp(D)$ is not simplicial.
\cref{thm:fixed} and \cref{prop:dict}(c) give $r$ and a configuration $(\lambda,\zeta,\mu^*)$ on $\Xi$ with value $v^*>0\ge \Vad_r(\Xi)$.
By \cref{lem:weak}, applied pointwise at $\mu^*$, every feasible affine $y$ has $q\T y(\mu^*)\ge v^*>\Vad_r(\Xi)\ge\rho_r(\Xi,\mu^*)$.
To move into $\relint\Xi$, let $\xi^\circ\in\relint\Xi$ and $\mu_\varepsilon=(1-\varepsilon)\mu^*+\varepsilon\xi^\circ$.
The function $\rho^{\mathrm{aff}}_r(\Xi,\cdot)$ is an infimum of affine functions over a set of rules that does not depend on $\mu$, hence concave.
Thus $\rho^{\mathrm{aff}}_r(\Xi,\mu_\varepsilon)\ge(1-\varepsilon)\rho^{\mathrm{aff}}_r(\Xi,\mu^*)+\varepsilon\rho^{\mathrm{aff}}_r(\Xi,\xi^\circ)\ge(1-\varepsilon)v^*+\varepsilon\rho_r(\Xi,\xi^\circ)$.
Since $\rho_r(\Xi,\xi^\circ)$ is finite and $\rho_r(\Xi,\cdot)\le\Vad_r(\Xi)\le0$, we get $\rho^{\mathrm{aff}}_r(\Xi,\mu_\varepsilon)>0\ge\rho_r(\Xi,\mu_\varepsilon)$ for small $\varepsilon>0$, and $\mu_\varepsilon\in\relint\Xi$.
\end{proof}

The attainment clause of \cref{thm:ms} is sharp, since for $\dot V_r(\xi)=|\xi_2|$ on the unit disc, the infimum is not attained at the boundary mean $(1,0)$ (see \S\appref{app:moment}{A.9}).

For a simplex $\Xi$, the LP of \cref{lem:moment} has the barycentric coordinates $\alpha$ of $\mu$ as unique feasible point, so $\rho_r(\Xi,\mu)=\sum_j\alpha_j\dot V_r(v_j)$ is the Edmundson--Madansky bound \citep{Madansky1959}, and the affine rule that interpolates optimal decisions at the vertices attains it, for every $D$.
For one recourse variable with complete recourse, $D$ is a simplex, so with a polytope support, a given mean and no lifting, the exactness result of \citet[Thm.~4]{BertsimasSimZhang2019} is a case of \cref{thm:ms}.

\begin{remark}[other ambiguity sets]\label{rem:specific}
Let $\cP$ be any set of laws on $\Xi$ and $M$ the set of their means.
Under $\cP$, an affine rule feasible on $\Xi$, as in $\rho^{\mathrm{aff}}_r$, has worst-case expected cost $\sup_{\mu\in M}q\T y(\mu)$, so the best affine value is at least $\sup_{\mu\in M}\rho^{\mathrm{aff}}_r(\Xi,\mu)\ge\sup_{\mu\in M}\rho_r(\Xi,\mu)$, regardless of $D$.
Affine rules can therefore be exact under $\cP$ only if the worst case over $\cP$ equals the mean-support value $\sup_{\mu\in M}\rho_r(\Xi,\mu)$.
Information beyond support and mean that lowers the worst case destroys exactness, even when $D$ and $\Xi$ are both simplices.

(a)~Type-1 Wasserstein ball.
Let $\dot V_r(\xi)=|\xi|$ on $\Xi=[-1,1]$ (rows $y\ge\pm\xi$ and $q=1$, so that $D$ is a segment), and let $\cP$ be the laws on $\Xi$ within type-1 Wasserstein distance $\frac15$ of $\delta_{1/2}$, that is, with $\E_P|\xi-\frac12|\le\frac15$.
Since $|\xi|\le|\xi-\frac12|+\frac12$, the worst case is $\frac7{10}$, attained at $\delta_{7/10}$.
But $M=[\frac3{10},\frac7{10}]$ and $\rho_r(\Xi,\mu)=1$ for every $\mu\in\Xi$, so the best affine value is at least $1$.

(b)~A fixed law $P$ with a positive density on a full-dimensional $\Xi$.
Let $r$ be affine with $\dot V_r$ finite on $\Xi$, and let $\mu$ be the mean of $P$.
Then $\mu$ lies in the interior of $\Xi$, since a law with a density is not carried by a supporting hyperplane of $\Xi$, so the infimum in \cref{lem:moment} is attained.
Since the expected cost of an affine rule is its cost at $\mu$, the best affine value is $\rho^{\mathrm{aff}}_r(\Xi,\mu)\ge\rho_r(\Xi,\mu)=\tau^*(\mu)=\E_P\tau^*\ge\E_P\dot V_r$ for an affine $\tau^*\ge\dot V_r$ on $\Xi$ (see \cref{lem:moment}).
Exactness makes these terms equal, so the continuous function $\tau^*-\dot V_r\ge0$ has zero integral against a positive density, and $\dot V_r=\tau^*$ is affine on $\Xi$.
Exactness therefore fails for some $r$ as soon as $D$ has two vertices $\lambda^1\neq\lambda^2$.
For $d=1$ and $\Xi=[0,1]$, take $r(\xi)=(1-\xi)c_1+\xi c_2$, with $c_k$ in the interior of the normal cone of $D$ at $\lambda^k$.
Then $\lambda^k$ uniquely maximizes $c_k\T\lambda$ over $D$, and $\dot V_r$ is finite on $[0,1]$ even if $D$ is unbounded, but not affine.
Indeed, if $\dot V_r$ were affine on $[0,1]$, a maximizer of $r(\frac12)\T\lambda$ over $D$ would maximize both $c_1\T\lambda$ and $c_2\T\lambda$, which is impossible.
For a general $\Xi$, replace $\xi$ in $r$ by an affine function that maps $\Xi$ onto $[0,1]$.
Moreover, under exactness, some affine rule costs $\dot V_r$ at every point of $\Xi$.
Indeed, for $y$ affine and feasible on $\Xi$, the affine functions $q\T y-\tau^*$ are nonnegative on $\Xi$ and their infimum at the interior point $\mu$ is $0$, hence so is their infimum in the uniform norm on $\Xi$, since a nonnegative affine function on $\Xi$ is bounded by a multiple of its value at $\mu$.
The attainment in \cref{prop:strong}, applied as in the proof of \cref{cor:tau}, then gives a feasible affine $y$ with $q\T y\le\tau^*=\dot V_r$, hence $q\T y=\dot V_r$, on $\Xi$.
So exactness under such a law forces optimality scenario by scenario, in the sense of \citet{GeorghiouTsoukalasWiesemann2026}.

(c)~Mean-absolute-deviation sets.
\citet[Sect.~4.3]{QiYang2026} take the laws on $\Xi=[0,1]$ with mean $\frac12$ and $\E_P|\xi-\frac12|\le\frac14$, and $\dot V_r=\max\{1,3\xi-1,\xi+\frac34,\frac32-3\xi\}$ (one row per piece, so $D$ is a simplex).
The worst case is $\frac32$.
It is attained by $\frac14\delta_0+\frac12\delta_{1/2}+\frac14\delta_1$, and the majorant $1+\frac\xi2+|\xi-\frac12|\ge \dot V_r$ certifies it, since its expectation $\frac54+\E_P|\xi-\frac12|$ is at most $\frac32$ for every law $P$ of the set.
But $\rho_r(\Xi,\frac12)=\frac12(\dot V_r(0)+\dot V_r(1))=\frac74$, so the best affine value is at least $\frac74>\frac32$.
\end{remark}

\section{Conclusion}\label{sec:concl}

Affine rules in two-stage robust linear programs are exact for all compact convex uncertainty sets and all affine right-hand sides if and only if $\persp(D)$ is simplicial, and the unit square detects every failure.
For a fixed uncertainty set, a guarantee valid for all right-hand sides requires a simplex or a simplicial $\persp(D)$, as it does for mean-support ambiguity across all means.
With fixed sign constraints and nonnegative costs, the characterization for all uncertainty sets survives, but neither the square test nor the characterization for a fixed set does.
Other families in which some rows keep a fixed right-hand side, including sign constraints with costs of both signs, remain open, and uncertain recourse costs, for which $D$ depends on $\xi$, are not treated here.

\section*{Declaration of competing interest}
The author declares no known competing financial interests or personal relationships that could have appeared to influence the work reported in this paper.

\section*{Declaration of generative AI and AI-assisted technologies in the manuscript preparation process}
During the preparation of this work, the author used Claude to assist in developing and checking mathematical arguments, searching the literature, and drafting the text.
The author reviewed and edited the content, verified every proof and example, and takes full responsibility for the content of the published article.

\section*{Data availability}
No data was used for the research described in the article.

\bibliographystyle{elsarticle-harv}

\ifx\appflag\yes
\clearpage
\section*{Online appendix (supplementary material)}
\setcounter{subsection}{0}
\renewcommand{\thesubsection}{A.\arabic{subsection}}
\renewcommand{\theHsubsection}{A.\arabic{subsection}}  %
\setcounter{equation}{0}
\renewcommand{\theequation}{S\arabic{equation}}
\renewcommand{\theHequation}{S\arabic{equation}}
\setcounter{theorem}{0}
\renewcommand{\thetheorem}{S\arabic{theorem}}
\renewcommand{\theHtheorem}{S\arabic{theorem}}

The sections of this appendix are numbered A.1--A.9, and its results S1, S2, \dots. Numbers without S refer to the article.
Sections A.1--A.4 complete the proofs of \cref{sec:model,sec:cones}, and A.5 treats earlier sufficiency results, rows with a zero right-hand side and sign constraints (see \cref{thm:sign}).
Sections A.6 and A.7 show that partitions and normal-fan data do not decide exactness, A.8 certifies the values of \cref{ex:segment}, and A.9 proves \cref{lem:moment}.

\subsection{The vertex LP and the proof of \texorpdfstring{\cref{prop:strong}}{Proposition~\ref{prop:strong}}}\label{app:strong}

\begin{lemma}[vertex LP]\label{lem:vertexLP}
Let $C=\conv\{v_1,\dots,v_N\}$.
Then $\Vaff_r(C)$ is the value of the LP
\[
\min_{z,y_0,Y}\bigl\{z \bigm| B(y_0+Yv_j)\ge r(v_j),\ q\T(y_0+Yv_j)\le z,\ j\le N\bigr\}.
\]
If the LP is feasible, its value is attained.
Moreover, $\Vaff_r(C)\ge\max_j\dot V_r(v_j)=\Vad_r(C)$.
\end{lemma}

\begin{proof}
For fixed $(y_0,Y)$, the constraints and the cost are affine in $\xi$, so feasibility on $C$ is feasibility at the $v_j$, and the maximal cost is attained at some $v_j$.
A feasible point satisfies $z\ge q\T y(v_j)\ge \dot V_r(v_j)>-\infty$, and a feasible LP that is bounded below attains its value.
Since $\dot V_r(\xi)=\sup_{\lambda\in D}r(\xi)\T\lambda$ is a supremum of affine functions of $\xi$, it is convex, and $\max_C\dot V_r=\max_j\dot V_r(v_j)$.
\end{proof}

We first take a polytope $C$, and show that the LP dual of the vertex LP of \cref{lem:vertexLP} is, after a change of variables, the maximization of the value over configurations. For each row $i$, the change of variables aggregates the multipliers of row $i$ at the vertices of $C$, whose sum gives the weight $\lambda_i$ and whose barycenter gives the scenario $\zeta_i$. We then approximate a compact convex set from inside by polytopes.

\emph{The dual LP.} Let $C=\conv\{v_1,\dots,v_N\}$. In the LP of \cref{lem:vertexLP}, we attach multipliers $\pi_j\in\R^m_+$ to the constraints $B(y_0+Yv_j)\ge r(v_j)$ and $\omega_j\ge0$ to $z-q\T(y_0+Yv_j)\ge0$. Its LP dual is
\begin{equation}\label{eq:dualLP}\tag{DLP}
\max\Bigl\{\textstyle\sum_jr(v_j)\T\pi_j \Bigm| \sum_j\omega_j=1,\ \sum_j(B\T\pi_j-\omega_jq)(1,v_j\T)=0,\ \pi\ge0,\ \omega\ge0\Bigr\},
\end{equation}
where the matrix equation, which we call the coupling constraint, comes from $y_0$ (first column) and from $Y$ (other columns). Let $\Delta_N$ be the unit simplex of $\R^N$. The dual is feasible, since any $\omega\in\Delta_N$ and $\pi_j=\omega_j\lambda^\circ$ with $\lambda^\circ\in D$ give a feasible point. By LP duality, if the primal LP is feasible, both values are finite, equal and attained. Otherwise, the dual is unbounded and both values are $+\infty$. It remains to match the feasible points of~\eqref{eq:dualLP} with configurations.

\emph{From~\eqref{eq:dualLP} to configurations.} Given a feasible $(\pi,\omega)$, let
\[
\lambda_i=\textstyle\sum_j\pi_{ji},\qquad \zeta_i=\sum_j\frac{\pi_{ji}}{\lambda_i}\,v_j\quad(i\in\supp\lambda),\qquad \bar\xi=\sum_j\omega_jv_j.
\]
These are convex combinations of the $v_j$, so $\zeta_i,\bar\xi\in C$ (if $\lambda_i=0$, then all $\pi_{ji}=0$). The first column of the coupling constraint gives $B\T\lambda=q\sum_j\omega_j=q$, so $\lambda\in D$. In the other columns, $\sum_jB\T\pi_jv_j\T=\sum_iB_i\T(\sum_j\pi_{ji}v_j)\T=\sum_{i\in\supp\lambda}\lambda_iB_i\T\zeta_i\T$ and $\sum_j\omega_jqv_j\T=q\bar\xi\T$, so these columns are~\eqref{eq:coupling}. Since each $r_i$ is affine, the objective is $\sum_jr(v_j)\T\pi_j=\sum_i\sum_j\pi_{ji}r_i(v_j)=\sum_i\lambda_ir_i(\zeta_i)$, the value of the configuration.

\emph{From configurations to~\eqref{eq:dualLP}.} Write $\zeta_i=\sum_j\beta_{ij}v_j$ and $\bar\xi=\sum_j\omega_jv_j$ with $\beta_{i\cdot},\omega\in\Delta_N$, and set $\pi_{ji}=\lambda_i\beta_{ij}$ (zero if $i\notin\supp\lambda$). Reversing the computation gives a feasible point of~\eqref{eq:dualLP} with the same objective. Both maps preserve feasibility and objective, so the suprema coincide and attainment transfers. The points $v_j$ need only generate $C$, which need not be full-dimensional.

\emph{Rows without dual weight.} Now let $C$ be compact and convex. Let $\bar\lambda\in\relint D$ and $S=\supp\bar\lambda$. Every $\lambda\in D$ vanishes outside $S$, for otherwise $\bar\lambda+\varepsilon(\bar\lambda-\lambda)$, which lies in $D$ for small $\varepsilon>0$, would have a negative coordinate. So, for $i\notin S$, the LP $\max\{\lambda_i \mid \lambda\in D\}$ has value $0$, and its dual $\min\{q\T u \mid Bu\ge e_i\}$ gives $u^i\in\R^n$ with $Bu^i\ge e_i$ and $q\T u^i=0$. Let $y'=\sum_{i\notin S}u^i$. Then $By'\ge0$, $(By')_i\ge1$ for $i\notin S$ and $\bar\lambda\T By'=q\T y'=0$, so $(By')_i=0$ for $i\in S$. Hence, if an affine rule $y$ satisfies the rows in $S$ on a compact set, then $y+ty'$, where the constant $t$ is the maximum of $(r_i-B_iy)^+$ over this set and over $i\notin S$, satisfies all the rows on this set, with the same cost. Deleting the rows outside $S$ therefore changes neither $\Vaff_r$ nor the attainment of the infimum, on any compact set. It changes neither the configurations nor their values, since their weights vanish outside $S$. We may thus assume that $\bar\lambda>0$.

\emph{Approximation from inside.} Let $\sigma$ be the supremum of the values of configurations on $C$. Let $(x_k)_{k\ge1}$ be dense in $C$ and $C_N=\conv\{x_1,\dots,x_N\}$, for $N$ large enough that $C_N$ and $C$ have the same affine hull. By the polytope case, $v_N=\Vaff_r(C_N)$ is the supremum of the values of configurations on $C_N$, which are configurations on $C$, so $v_N\le\sigma\le\Vaff_r(C)$ by \cref{lem:weak}. If $v=\sup_Nv_N$ is infinite, the three terms are $+\infty$. Otherwise, it remains to find an affine rule with $By\ge r$ and $q\T y\le v$ on $C$. Let $\mathcal L$ be the space of the pairs $(y_0,Y)$ such that $By(\xi)=0$ for every $\xi\in C$, and let $G_N$ be the set of the pairs $(y_0,Y)\in\mathcal L^\perp$ such that $By\ge r$ and $q\T y\le v$ on $C_N$. Adding an element of $\mathcal L$ to a rule changes neither $By$ nor $q\T y=\bar\lambda\T By$ on $C$, so $G_N$ is nonempty by \cref{lem:vertexLP}, since $v_N\le v$. It is closed and convex. If $(y_0,Y)$ is a direction of recession of $G_N$, then $By\ge0$ and $\bar\lambda\T By=q\T y\le0$ on $C_N$, hence $By=0$ on $C_N$, because $\bar\lambda>0$, and then on $C$, because $C$ lies in the affine hull of $C_N$. So $(y_0,Y)\in\mathcal L\cap\mathcal L^\perp=\{0\}$, and $G_N$ is compact. The sets $G_N$ decrease as $N$ grows, so they have a common point, which is a rule with $By\ge r$ and $q\T y\le v$ on every $C_N$, hence on $C$ by continuity. This gives $\Vaff_r(C)\le v\le\sigma\le\Vaff_r(C)$ and the attainment of the infimum.

\emph{Attainment of the supremum.} For a polytope, this was shown above. If $D$ is bounded, the configurations on $C$, written as $(\lambda,(\lambda_i\zeta_i)_i,\bar\xi)$, form a compact set, on which the value $\sum_i(\lambda_ir_{0,i}+R_i\lambda_i\zeta_i)$ is continuous.\qed

The identity of \cref{prop:strong} is an instance of conic duality for the semi-infinite program~\eqref{eq:Vaff}. The proof above uses only LP duality and a compactness argument, and needs no constraint qualification. For a polytope $C$, the dual LP~\eqref{eq:dualLP} is also the first-level reformulation-linearization relaxation \citep{SheraliAlameddine1992} of a disjoint bilinear program (for bounded $D$, see \citealp[Thm.~1 and Example~1]{ZhenMarandiDeMoorDenHertogVandenberghe2022}).

\subsection{Proof of \texorpdfstring{\cref{lem:hom}}{Lemma~\ref{lem:hom}}}\label{app:hom}

Part~(a) identifies the extreme rays of $\persp(D)$ and its dimension, and part~(b) reduces simpliciality to counting these rays.

(a) \emph{Generators.} Let $(w,t)\in\persp(D)$. If $t>0$, then $w/t\in D=\conv\{\lambda^k \mid k\in[K]\}+\cone\{\eta^l \mid l\in[L]\}$. If $t=0$, then $w\in\rec D=\cone\{\eta^l \mid l\in[L]\}$. The reverse inclusion is clear, and $\persp(D)\subseteq\R^m_+\times\R_+$ is pointed. Every extreme ray is therefore spanned by a generator.

\emph{Extreme rays.} Conversely, we show that each generator spans an extreme ray. Let $(\lambda^k,1)=(a,s)+(b,u)$ with both summands in $\persp(D)$. If $s,u>0$, then $\lambda^k=s(a/s)+u(b/u)$ with $a/s,b/u\in D$ and $s+u=1$, so $a/s=b/u=\lambda^k$. If $s=0$, then $a\in\rec D$ and $b=\lambda^k-a\in D$. Since also $\lambda^k+a\in D$, the extremality of $\lambda^k$ gives $a=0$. Likewise $(\eta^l,0)=(a,s)+(b,u)$ forces $s=u=0$ and $a,b\in\rec D$, hence $a,b\in\R_+\eta^l$. The rays are pairwise distinct, because the vertices are distinct and the last coordinate separates vertices from rays. For the dimension, the identity $(\eta,0)=(\lambda^1+\eta,1)-(\lambda^1,1)$ shows that $\persp(D)\subseteq\spn(D\times\{1\})$. This span has dimension $\dim D+1$, because $0\notin\operatorname{aff}(D\times\{1\})$, and $\persp(D)\supseteq D\times\{1\}$.

(b) A pointed polyhedral cone of dimension $N$ is generated by its extreme rays. If it has exactly $N$ of them, their generators span an $N$-dimensional space and are therefore linearly independent. Conversely, a cone generated by $N$ linearly independent vectors has exactly these $N$ extreme rays. With $N=\dim D+1$, part~(a) shows that $\persp(D)$ is simplicial if and only if $K+L=\dim D+1$. If $D$ is bounded, then $L=0$, and $K=\dim D+1$ means that $D$ is a simplex. If $\dim D=0$, then $K=1$ and $L=0$. If $\dim D=1$, then $D$ is a segment or a ray, since it contains no line, so $K+L=2$.\qed

\subsection{The minimal product, the proof of \texorpdfstring{\cref{prop:dict}}{Proposition~\ref{prop:dict}} and the case \texorpdfstring{$q=0$}{q=0}}\label{app:dict}

We use the notation $g_k=(\lambda^k,1)$ and $h_l=(\eta^l,0)$ of \cref{sec:dict}.

\emph{Limits of mixtures.} The generators $h_lu\T$ of $\Kmin$ carry a recession direction and are not matrices of mixtures, but a mixture plus a multiple of one of them is a limit of mixtures, since, for $u=(1,\xi)$ and $u'=(1,\xi')$ with $\xi,\xi'\in C$,
\[
\alpha g_ku'^{\top}+\beta h_lu\T=\lim_{\varepsilon\downarrow0}\bigl[(\alpha-\varepsilon)g_ku'^{\top}+(\varepsilon g_k+\beta h_l)u\T\bigr]
\]
and $\varepsilon g_k+\beta h_l=\varepsilon(\lambda^k+\frac\beta\varepsilon\eta^l,1)$ with $\lambda^k+\frac\beta\varepsilon\eta^l\in D$.

\emph{Closedness of $\Kmin$.} The cone $\Kmin$ is closed. Indeed, every element of $\Kmin$ is a sum $\sum_eg_eu_e\T$ over the $K+L$ generators $g_e$ of $\persp(D)$, with $u_e=s_e(1,\xi_e)\in\persp(C)$, and its first column is $\sum_es_eg_e$.
If a sequence of such sums converges, the $s_e$ stay bounded because $\persp(D)$ is pointed, so along a subsequence each $u_e$ converges in $\persp(C)$, and the limit lies in $\Kmin$.

\begin{proof}[Proof of \cref{prop:dict}]
(a) The condition $\Zh\varphi\in\persp(D)$ has two parts, $\Zh\varphi\ge0$ and $B\T(Z\varphi)=(b\T\varphi)q$.
The first holds for every $\varphi\in\persp(C)^{\oplus}$ if and only if every row of $\Zh$ lies in $\persp(C)^{\oplus\oplus}=\persp(C)$.
The second is linear in $\varphi$, and $\persp(C)^{\oplus}$ spans $\R^{1+d}$ because $\persp(C)$ is pointed, so it holds for every such $\varphi$ if and only if $B\T Z=qb\T$.
Moreover, if $\Zh\in\Kmax$, writing each unit vector of $\R^{1+d}$ as a linear combination of elements $\varphi$ of $\persp(C)^{\oplus}$ shows that each column of $\Zh$ is a linear combination of vectors $\Zh\varphi\in\persp(D)$, hence lies in $\spn\persp(D)$.
For $b_0=1$, since $b$ and the rows of $Z$ lie in $\persp(C)$, write $b=(1,\bar\xi\T)$ with $\bar\xi\in C$, and $Z_i=\lambda_i(1,\zeta_i\T)$ with $\lambda_i\ge0$ and $\zeta_i\in C$ ($\zeta_i$ arbitrary if $\lambda_i=0$).
The first column of $B\T Z=qb\T$ reads $B\T\lambda=q$, the other columns read~\eqref{eq:coupling}, and $\ell_r(\Zh)=\sum_i\lambda_ir_i(\zeta_i)$.

(b) The first identity is~(a) combined with \cref{prop:strong}.
Recall that $\Kmin$ is generated by the matrices $(\lambda^k,1)(1,\xi\T)$ and $(\eta^l,0)(1,\xi\T)$ with $\xi\in C$.
A nonnegative combination of finitely many of them, with coefficients $\alpha_s$ on $(\lambda^{k_s},1)(1,\xi_s\T)$ and $\beta_t$ on $(\eta^{l_t},0)(1,\xi_t'^{\top})$, has $b_0=\sum_s\alpha_s$ and $\ell_r=\sum_s\alpha_s(\lambda^{k_s})\T r(\xi_s)+\sum_t\beta_t(\eta^{l_t})\T r(\xi'_t)$.
If $(\eta^l)\T r(\xi)>0$ for some $l$ and some $\xi\in C$, both sides of the second identity are $+\infty$.
Otherwise the supremum over $b_0=1$ is $\max_k\max_{\xi\in C}(\lambda^k)\T r(\xi)=\max_C\dot V_r=\Vad_r(C)$.

(c) The ``if'' part follows from~(b).
Conversely, suppose that $\Kmin\neq\Kmax$, and let $\Zh\in\Kmax\setminus\Kmin$.
To normalize $\Zh$ into a configuration, we first make its entry $b_0$ positive.
Let $\Zh_0=(\lambda^1,1)(1,\hat\xi\T)\in\Kmin$, with $\hat\xi\in C$.
Since $\Kmin$ is closed, $\Zh+\varepsilon\Zh_0\in\Kmax\setminus\Kmin$ for small $\varepsilon>0$, and its $b_0$ is at least $\varepsilon$, since the bottom row of $\Zh$ lies in $\persp(C)$ by~(a).
Dividing by $b_0$ gives, by~(a), the matrix of a configuration on $C$ outside $\Kmin$.

Now let $\Zh^*=\stackmat{Z^*}{b^{*\top}}$ be the matrix of any configuration on $C$ outside $\Kmin$.
We find $[r_0\ R]$ with $\ell_r\le0$ on $\Kmin$ and $\ell_r(\Zh^*)>0$.
Since $\Kmin$ is closed, there is $\Omega=\stackmat{\Omega_Z}{\Omega_b\T}$ with $\langle\Omega,\cdot\rangle\le0$ on $\Kmin$ and $\langle\Omega,\Zh^*\rangle>0$.
Unlike $\ell_r$, this functional may depend on the bottom row $b$, and we remove this dependence.
If $q\neq0$, pick $y^\circ$ with $q\T y^\circ=1$.
Both cones lie in the subspace $\{B\T Z=qb\T\}$, on which $b=Z\T By^\circ$, so there $\langle\Omega,\Zh\rangle=\ell_r(\Zh)$ for $[r_0\ R]:=\Omega_Z+By^\circ\Omega_b\T$.
If $q=0$, then $\persp(D)$ is generated by $(0,1)$ and the $(\eta^l,0)$, so $\Kmin$ is generated by the matrices $\stackmat{0}{u\T}$ and $\stackmat{\eta^lu\T}{0}$ with $u\in\persp(C)$.
The former give $\Omega_b\T u\le0$ for $u\in\persp(C)$, hence $\Omega_b\T b^*\le0$, and the latter give $\langle\Omega_Z,Z\rangle\le0$ on $\Kmin$.
So $[r_0\ R]:=\Omega_Z$ satisfies $\ell_r\le0$ on $\Kmin$ and $\ell_r(\Zh^*)\ge\langle\Omega,\Zh^*\rangle>0$.

In both cases, (b) gives $\Vad_r(C)\le0$, so $\dot V_r$ is finite on $C$, while the configuration has value $\ell_r(\Zh^*)>0$, so $\Vaff_r(C)>0$ by \cref{lem:weak}.
If $q=0$, the condition $B\T Z=qb\T$ of~(a) does not involve $b$, so $\stackmat{sZ^*}{(1,\hat\xi\T)}\in\Kmax$ for every $s\ge0$, and~(b) gives $\Vaff_r(C)\ge s\,\ell_r(\Zh^*)$ for every $s\ge0$, that is, $\Vaff_r(C)=+\infty$.
\end{proof}

We describe $\Kmin$ and $\Kmax$ when $q=0$, as used in \cref{rem:dim}. Then $\persp(D)=D\times\R_+$, whose generators are $(\eta^l,0)$ and $(0,1)$, and $B\T Z=qb\T$ no longer ties $b$ to $Z$. By \cref{prop:dict}(a), $\Kmax=\{\stackmat{Z}{b\T} \mid Z\in M_{\max},\ b\in\persp(C)\}$ with $M_{\max}=\{Z \mid \text{rows in }\persp(C),\ B\T Z=0\}$. Likewise, from these generators, $\Kmin$ is the same set with $M_{\min}=\cone\{gu\T \mid g\in D,\ u\in\persp(C)\}$ in place of $M_{\max}$. By definition $M_{\min}=D\otmin\persp(C)$, and the argument of the proof of \cref{prop:dict}(a), with the cone $D=\{w\ge0 \mid B\T w=0\}$ in place of $\persp(D)$, gives $M_{\max}=D\otmax\persp(C)$. Hence $\Kmin=\Kmax$ if and only if the pair $(D,\persp(C))$ is nuclear. Since $\persp(D)=D\times\R_+$, the cone $\persp(D)$ is simplicial if and only if $D$ is.

\subsection{Lemmas on cones}\label{app:cones}

This section proves \cref{lem:square}, then gives a criterion for simpliciality (see \cref{lem:identity}), used for the polar witness and in \cref{prop:covnec}, and transfers the square witness to quadrilaterals and to quadrilateral faces (see \cref{lem:quad,prop:face}). We use the following fact, which holds for any convex cone $\Gamma$ by the definition of an extreme ray:
\begin{itemize}
\item[$(\star)$] if $g$ spans an extreme ray of $\Gamma$ and $g=\sum_ax_a$ with $x_a\in\Gamma$, then every $x_a\in\R_+g$.
\end{itemize}

\begin{proof}[Proof of \cref{lem:square}]
Let $C=[0,1]^2$ and write $\Gamma=\persp(D)$. We assume $\Kmin=\Kmax$ and show that $\Gamma$ is simplicial. Steps~1--2 turn $\Kmin=\Kmax$ into a decomposition property of $\Gamma$, Step~3 extends it to longer relations, and Step~4 shows that it excludes linear dependence among the extreme rays. The cone $\persp(C)^{\oplus}$ is generated by the facet inequalities $\xi_1\ge0$, $\xi_2\ge0$, $1-\xi_1\ge0$, $1-\xi_2\ge0$, that is, by $\varphi_1=(0,1,0)$, $\varphi_2=(0,0,1)$, $\varphi_3=(1,-1,0)$ and $\varphi_4=(1,0,-1)$, with the single relation $\varphi_1+\varphi_3=\varphi_2+\varphi_4$.

\emph{Step 1: $\Kmax$ as quadruples in $\Gamma$.}
The map $\Zh\mapsto(x_a)_{a\le4}=(\Zh\varphi_a)_a$ is a bijection from $\Kmax$ onto $\{x\in \Gamma^4 \mid x_1+x_3=x_2+x_4\}$. Indeed, $\Zh\in\Kmax$ if and only if $\Zh\varphi_a\in\Gamma$ for $a\le4$, and $\varphi_1,\varphi_2,\varphi_3$ form a basis of $\R^3$.

\emph{Step 2: $\Kmin$ as the quadruples with a refinement.}
Let $\Zh=\sum_jk_j(1,v_j\T)$ with $k_j\in\Gamma$ and $v_1,\dots,v_4=(0,0),(1,0),(1,1),(0,1)$. Every element of $\Kmin$ has this form, since $gu\T=\sum_j(\mu_jg)(1,v_j\T)$ when $u=\sum_j\mu_j(1,v_j)$ with $\mu\ge0$. Then $x_1=k_2+k_3$, $x_3=k_4+k_1$, $x_2=k_3+k_4$ and $x_4=k_1+k_2$. Thus $\Zh\in\Kmin$ if and only if the relation $x_1+x_3=x_2+x_4$ has a $2\times2$ refinement in $\Gamma$, that is, elements $c_{ij}\in\Gamma$ whose row sums are $x_1,x_3$ and whose column sums are $x_2,x_4$. Indeed, $(c_{ij})=\bigl(\begin{smallmatrix}k_3&k_2\\k_4&k_1\end{smallmatrix}\bigr)$ is such a refinement. Conversely, a refinement defines $k_1=c_{22}$, $k_2=c_{12}$, $k_3=c_{11}$, $k_4=c_{21}$, whose matrix $\sum_jk_j(1,v_j\T)$ has the same $(x_a)$ and hence equals $\Zh$ by Step~1. Since $\Kmin=\Kmax$, every such relation in $\Gamma$ therefore has a $2\times2$ refinement.

\emph{Step 3: $I\times J$ refinements.}
We show by induction on $I+J$ that every relation $\sum_{i\le I}a_i=\sum_{j\le J}b_j$ in $\Gamma$ has an $I\times J$ refinement, with row sums $a_i$ and column sums $b_j$. The case $I=1$ or $J=1$ is trivial, so let $I,J\ge2$. We first refine $a_1+a'=b_1+b'$, where $a'=\sum_{i\ge2}a_i$ and $b'=\sum_{j\ge2}b_j$, which gives $c_{11}+c_{1*}=a_1$, $c_{*1}+c_{**}=a'$, $c_{11}+c_{*1}=b_1$ and $c_{1*}+c_{**}=b'$. The relation $c_{*1}+c_{**}=\sum_{i\ge2}a_i$ has $I+1<I+J$ terms, since $J\ge2$, and its refinement writes $a_i=u_i+u'_i$ with $\sum_iu_i=c_{*1}$ and $\sum_iu'_i=c_{**}$. Then $c_{1*}+\sum_{i\ge2}u'_i=c_{1*}+c_{**}=\sum_{j\ge2}b_j$ is a relation with $I+J-1$ terms, and its refinement gives the $c_{ij}$ with $j\ge2$. The blocks fit together into the refinement
\[
\begin{array}{c|cccc}
 & b_1 & b_2 & \cdots & b_J\\ \hline
a_1 & c_{11} & c_{12} & \cdots & c_{1J}\\
a_i\ (i\ge2) & u_i & c_{i2} & \cdots & c_{iJ}
\end{array}
\]
Its row and column sums are $a_i$ and $b_j$, by the identities above.

\emph{Step 4: refinements exclude linear dependence.}
Let $g_1,\dots,g_E$ span the extreme rays of $\Gamma$, and suppose that $\sum_{e\in P}\alpha_eg_e=\sum_{e\in Q}\beta_eg_e$ for some disjoint $P,Q$ and $\alpha,\beta>0$. Both $P$ and $Q$ are nonempty because $\Gamma$ is pointed. Step~3 gives $c_{ee'}\in\Gamma$ with $\sum_{e'}c_{ee'}=\alpha_eg_e$ and $\sum_ec_{ee'}=\beta_{e'}g_{e'}$. By $(\star)$, applied to the row and column sums, $c_{ee'}\in\R_+g_e\cap\R_+g_{e'}=\{0\}$, so $\alpha_eg_e=0$, a contradiction.
\end{proof}

The next lemma, used for the polar witness and in \cref{prop:covnec}, shows that $\Gamma$ is simplicial as soon as the identity map lies in the minimal tensor product of $\Gamma$ and $\Gamma^{\oplus}$.

\begin{lemma}\label{lem:identity}
Let $\Gamma$ be a pointed polyhedral cone whose extreme rays are spanned by $g_1,\dots,g_E$. Suppose there are $x_a\in\Gamma$ and linear functionals $\varphi_a\ge0$ on $\Gamma$ with $g_e=\sum_a\varphi_a(g_e)x_a$ for every $e$. Then $g_1,\dots,g_E$ are linearly independent.
\end{lemma}

\begin{proof}
We find, for each $e$, a functional $\varphi_a$ that vanishes at every generator but $g_e$. By $(\star)$, $x_a\in\R_+g_e$ whenever $\varphi_a(g_e)>0$. Since $g_e\neq0$, some $a_e$ has $\varphi_{a_e}(g_e)>0$ and $x_{a_e}\neq0$. If $\varphi_{a_e}(g_{e'})>0$ for some $e'\neq e$, then $x_{a_e}\in\R_+g_e\cap\R_+g_{e'}=\{0\}$, a contradiction. Consequently, $\varphi_{a_e}$ is positive at $g_e$ and vanishes at every other generator. Applying $\varphi_{a_e}$ to a vanishing combination $\sum_{e'}c_{e'}g_{e'}=0$ gives $c_e=0$.
\end{proof}

\paragraph{The polar witness}
When $\persp(D)$ is not simplicial, a gap also appears on an explicit polytope built from $D$ alone, the polar of $\bar\lambda-D$ for $\bar\lambda\in\relint D$. Unlike the square, this witness comes with an explicit certifying configuration, whose matrix is the identity in suitable coordinates, and the construction is reused for sign constraints (see \cref{prop:covnec}).

For a set $X\subseteq\R^p$, the polar set is $X^\circ=\{x\in\R^p \mid x\T\theta\le1\ \forall\theta\in X\}$. When $X$ is a cone, $X^\circ=-X^{\oplus}$.
Let $p=\dim D$, $\bar\lambda\in\relint D$ and $S=\supp\bar\lambda$. Let $\delta^1,\dots,\delta^p$ be a basis of $\lin D$, which is the set $\{\delta \mid B\T\delta=0,\ \delta_i=0\ \forall i\notin S\}$ (see below), and put
\[
\psi_i=(\delta^1_i,\dots,\delta^p_i)/\bar\lambda_i\quad(i\in S),\qquad C_{\bar\lambda}=\conv(\{0\}\cup\{\psi_i \mid i\in S\})\subset\R^p.
\]
The $\psi_i$ span $\R^p$, since the $\delta^l$ are linearly independent and supported on $S$, so $C_{\bar\lambda}$ has dimension $p$. Write $\theta\in\R^p$ for the coordinates of $\lin D$ in the basis $(\delta^l)$. We show below that $C_{\bar\lambda}=(\bar\lambda-D)^\circ$ in these coordinates, that $\persp(C_{\bar\lambda})$ is the dual cone of $\persp(D)$, and that the configuration $(\bar\lambda,(\psi_i),0)$ on $C_{\bar\lambda}$, with value $f(r)=\sum_i\bar\lambda_ir_i(\psi_i)$, has as its matrix $\Zh$ the matrix of an isomorphism $\Psi$ of $\R^{1+p}$ onto $\spn\persp(D)$, which is the identity in these coordinates. If $\persp(D)$ is not simplicial, $\Psi$ does not lie in $\Kmin$, by \cref{lem:identity}. Then \cref{prop:dict}(c) gives an affine $r$ with $f(r)>0\ge \Vad_r(C_{\bar\lambda})$, and $\Vaff_r(C_{\bar\lambda})\ge f(r)$ by \cref{lem:weak}. The set $C_{\bar\lambda}$ and the configuration are explicit, and $r$ solves an LP whose constraints are indexed by the generators of $\Kmin$.

\emph{The subspace $\lin D$.} If some $\lambda'\in D$ had $\lambda'_i>0$ with $i\notin S$, then $\bar\lambda+\varepsilon(\bar\lambda-\lambda')\in D$ for small $\varepsilon>0$, because $\bar\lambda\in\relint D$, yet its $i$-th coordinate is negative. Hence $D-\bar\lambda$ lies in the set $\{\delta \mid B\T\delta=0,\ \delta_i=0\ \forall i\notin S\}$. Conversely, $\bar\lambda+\delta\in D$ for every sufficiently small $\delta$ in that set, since $\bar\lambda_i>0$ for $i\in S$. This set is therefore $\lin D$.

\emph{The dual cone.} The map $\Psi(s,\theta)=(s\bar\lambda+\sum_l\theta_l\delta^l,s)$ is an isomorphism of $\R^{1+p}$ onto $\spn\persp(D)$. For $i\in S$, the $i$-th coordinate of $\Psi(s,\theta)$ is $\bar\lambda_i(s+\psi_i\T\theta)$, and the other coordinates of the first block vanish. Hence $\Psi^{-1}(\persp(D))=\{(s,\theta) \mid s\ge0,\ s+\psi_i\T\theta\ge0,\ i\in S\}$, whose dual cone is $\cone\{(1,0),(1,\psi_i)\}=\persp(C_{\bar\lambda})$. With $s=1$, $\bar\lambda-D$ corresponds to $\{\theta \mid \psi_i\T\theta\le1,\ i\in S\}$, whose polar is $C_{\bar\lambda}$.

\emph{The configuration.} The coupling of $(\bar\lambda,(\psi_i),0)$ is $[B\T\delta^1,\dots,B\T\delta^p]=0$, and its matrix $\Zh$, with rows $\bar\lambda_i(1,\psi_i\T)=(\bar\lambda_i,\delta^1_i,\dots,\delta^p_i)$ and bottom row $(1,0)$, is that of $\Psi$. If it lay in $\Kmin$, say $\Psi=\sum_ax_au_a\T$, then every $g\in\persp(D)$ would satisfy $g=\sum_ax_a(u_a\T\Psi^{-1}g)$ with $u_a\T\Psi^{-1}\ge0$ on $\persp(D)$, and $\persp(D)$ would be simplicial by \cref{lem:identity}.

For \cref{ex:l1}, $\bar\lambda=\frac12\one$ and $\delta^l=\frac12(e_{l+}-e_{l-})$ give $\psi_{l\pm}=\pm e_l$, so $C_{\bar\lambda}=\conv\{\pm e_l\}$ is the set $C$ of that example, and $f(r)=d$. Since $\persp(C_{\bar\lambda})$ is the dual cone of $\persp(D)$, the polar witness is the case of a cone paired with its dual in Barker's conjecture, settled by \citet{BarkerLoewy1975} and \citet{Tam1977} (see also \citealp[Thm.~7.2]{vanDobbenDeBruyn2022arXiv}).

The next lemma shows that every convex quadrilateral behaves like the square. It gives the equivalence stated in parentheses in \cref{thm:main}(ii) and is used in \cref{prop:face}.

\begin{lemma}\label{lem:quad}
Let $Q\subset\R^d$ be a convex quadrilateral (a two-dimensional polytope with four vertices). There is an injective linear map $G:\R^3\to\R^{1+d}$ with $G(\persp([0,1]^2))=\persp(Q)$. If $d=2$, then $\Zh\mapsto\Zh G\T$ maps $\persp(D)\otmax\persp([0,1]^2)$ onto $\persp(D)\otmax\persp(Q)$ and the corresponding minimal products onto each other, so one pair is nuclear if and only if the other is.
\end{lemma}

\begin{proof}
We send the generators of $\persp([0,1]^2)$ to positive multiples of those of $\persp(Q)$, using the affine relation among the vertices of $Q$. Let $v_1,\dots,v_4$ be the vertices of $Q$ in cyclic order and $u_j=(1,v_j)$. The vectors $u_1,u_2,u_3$ are linearly independent, and $u_4=\sum_{j\le3}a_ju_j$ with $\sum_ja_j=1$ and $a_1,a_3>0>a_2$. Indeed, in the plane of $Q$, $v_2$ and $v_4$ lie on opposite sides of the diagonal through $v_1,v_3$, $v_4$ lies on the same side as $v_1$ of the edge line through $v_2,v_3$, and $v_4$ lies on the same side as $v_3$ of the edge line through $v_1,v_2$. For the square, the vectors $u'_j=(1,0,0),(1,1,0),(1,1,1),(1,0,1)$ satisfy $u'_4=u'_1-u'_2+u'_3$. Define $G$ by $Gu'_1=a_1u_1$, $Gu'_2=-a_2u_2$ and $Gu'_3=a_3u_3$. Then $Gu'_4=u_4$, so $G$ maps the generators of $\persp([0,1]^2)$ onto positive multiples of those of $\persp(Q)$. If $d=2$, $G$ is invertible. By \cref{prop:dict}(a), $\Zh$ lies in the maximal product for the square if and only if $\Zh G\T$ lies in that for $Q$, and $gu\T\mapsto g(Gu)\T$ maps the generators of the minimal products onto each other.
\end{proof}

When $C$ is a polytope with a quadrilateral two-dimensional face, the next proposition gives the gap of \cref{thm:fixed} without Barker's conjecture, by carrying a square witness to the face.

\begin{proposition}\label{prop:face}
Let $C\subset\R^d$ be a polytope with a two-dimensional face $F$ that is a quadrilateral. If $\persp(D)$ is not simplicial, then $\persp(D)\otmin\persp(C)\neq\persp(D)\otmax\persp(C)$.
\end{proposition}

\begin{proof}
\emph{A witness in the maximal product.} Let $G$ be as in \cref{lem:quad} for $Q=F$. By \cref{lem:square}, some $\Zh_\square$ lies in $\persp(D)\otmax\persp([0,1]^2)$ but not in $\persp(D)\otmin\persp([0,1]^2)$. Its rows $z$ lie in $\persp([0,1]^2)$ and $B\T Z_\square=qb_\square\T$, so the rows $Gz$ of $\Zh=\Zh_\square G\T$ lie in $\persp(F)\subseteq\persp(C)$, and $B\T Z=qb\T$ still holds. By \cref{prop:dict}(a), $\Zh\in\persp(D)\otmax\persp(C)$.

\emph{It is not in the minimal product.} Write $F=C\cap\{\alpha\T\xi=\beta\}$ with $\alpha\T\xi\le\beta$ on $C$, so that $h=(\beta,-\alpha)\in\persp(C)^{\oplus}$ and $\persp(C)\cap h^\perp=\persp(F)$. Suppose that $\Zh=\sum_ag_au_a\T$ with $0\neq g_a\in\persp(D)$ and $u_a\in\persp(C)$. Since the rows of $\Zh$ lie in $h^\perp$, $0=\Zh h=\sum_a(u_a\T h)g_a$ with $u_a\T h\ge0$. Since $\persp(D)$ is pointed, every $u_a\T h=0$, so $u_a\in\persp(F)$, that is, $u_a=G\tilde u_a$ with $\tilde u_a\in\persp([0,1]^2)$. Thus $(\Zh_\square-\sum_ag_a\tilde u_a\T)G\T=0$. Since $G\T$ is surjective, $\Zh_\square=\sum_ag_a\tilde u_a\T$ lies in $\persp(D)\otmin\persp([0,1]^2)$, a contradiction.
\end{proof}

\paragraph{Restriction to spans}
The result of \citet[Thm.~A]{AubrunLamiPalazuelosPlavala2021} used in the proof of \cref{thm:fixed} is stated for cones that span their ambient space, and $\persp(D)$ does not span $\R^{m+1}$ in general, so we restrict both cones to their spans. Call a cone \emph{proper} in a subspace if it is closed, convex and pointed and spans that subspace. The cones $\persp(D)$ and $\persp(C)$ are closed, convex and pointed, hence proper in their spans. Every element of $\Kmax$ has its columns in $\spn\persp(D)$ and its rows in $\spn\persp(C)$ (see \cref{prop:dict}(a)), and every linear functional on $\spn\persp(C)$ that is nonnegative on $\persp(C)$ extends to an element of $\persp(C)^{\oplus}$, and likewise for $\persp(D)$. Hence $\Kmin$ and $\Kmax$ are also the minimal and maximal tensor products of these proper cones in $\spn\persp(D)\otimes\spn\persp(C)$, which is the setting of \citet{AubrunLamiPalazuelosPlavala2021} and, through compact bases, of \citet{NamiokaPhelps1969}.

\paragraph{Notes on the results on cones}
\citet[Thm.~2.2]{NamiokaPhelps1969} showed that a compact convex set is a simplex if and only if its minimal and maximal tensor products with every compact convex set coincide, and if and only if they coincide for a square. Applied to a compact base of $\persp(D)$, this gives \cref{thm:main} through \cref{prop:dict}. The sufficiency direction is due to \citet{NamiokaPhelps1969} (see \citealp{AubrunLamiPalazuelosPlavala2021}) and was proved again by \citet{Barker1976} (see \citealp{vanDobbenDeBruyn2022arXiv}). As observed in \citet{AubrunLamiPalazuelosPlavala2021}, the case of a cone paired with its dual, which the polar witness of \S\ref{app:cones} realizes, is equivalent to the generalized no-broadcasting theorem \citep{BarnumBarrettLeiferWilce2007}. On convexification over a polytope times a simplex, see also \citet{DavarniaRichardTawarmalani2017}. The proof of the polyhedral case of Barker's conjecture by \citet[Thm.~7.8]{vanDobbenDeBruyn2022arXiv} reduces, through faces and vertex figures, to three-dimensional cones \citep[Lemmas~7.5--7.6]{vanDobbenDeBruyn2022arXiv}, and treats these by counting faces \citep[Lemma~7.7]{vanDobbenDeBruyn2022arXiv}. \cref{prop:face} proves directly the face case of this reduction for one factor \citep[cf.][Props.~6.16 and~6.18]{vanDobbenDeBruyn2022arXiv}, combined with \cref{lem:square}. When $C$ is not a polytope, $\persp(C)$ is not polyhedral, and the necessity part of \cref{thm:fixed} uses the general statement of \citet[Thm.~A]{AubrunLamiPalazuelosPlavala2021}.

\subsection{Earlier sufficiency results, sign constraints and the covering setting}\label{app:covering}

We relate sufficiency to earlier results, then prove the claims of \cref{rem:restricted}(b) and \cref{thm:sign} on rows with a zero right-hand side.

\emph{The general case.} For polytope uncertainty sets, sufficiency in \cref{thm:main}, including unbounded $D$, follows readily from the duality of \citet[Thms.~1--2, Prop.~1]{BertsimasDeRuiter2016} and the interpolation argument of \citet[Thm.~1]{BertsimasGoyal2012}. After an epigraph reformulation, a split of free variables and a translation of $C$ into the nonnegative orthant, the dual uncertainty set of \citet{BertsimasDeRuiter2016} is the normalized $\persp(D)$. The argument of \citet{BertsimasGoyal2012}, stated for a full-dimensional simplex in $\R^m_+$, applies to this possibly lower-dimensional set.

Related conditions based on simplex uncertainty sets are in \citet[Thm.~4]{ZhenDenHertogSim2018} and \citet[Cor.~2]{BenAmeurOuorouWangZotkiewicz2018}.

\emph{Covering problems.} \citet[Lemma~2.4]{ElHousniGoyal2017} state their lemma for the dualized problem, with nonnegative data and a full-dimensional simplex dual set containing $0$. They transfer it to the primal problem through their restatement of \citet[Thm.~2]{BertsimasDeRuiter2016}. It serves mainly as a tool for their approximation result \citep[Lemma~2.5]{ElHousniGoyal2017}, applied to a simplex that sandwiches the dual set. In this setting a simplex dual set makes even static rules exact (see \cref{prop:EHG} below).

\emph{Rows with zero right-hand side.} The next proposition is the sufficient condition of \cref{rem:restricted}(b), and the sufficiency part of \cref{thm:sign}. We prove it by the factorization argument of \cref{lem:factor}, applied to the rows in $U$ only, with a general dual basis in place of the own coordinates used in that proof, which $\pi_U\persp(D)$ need not have.

\begin{proposition}\label{prop:zerorhs}
Let $F$ be a set of rows, $U$ the other rows, and $\pi_U$ the map that deletes the coordinates in $F$. If $\pi_U\persp(D)$ is simplicial, then $\Vaff_r(C)=\Vad_r(C)$ for every compact convex set $C$ and every affine $r$ with $r_F\equiv0$.
\end{proposition}

\begin{proof}
Let $C$ be a compact convex set and $r$ affine with $r_F\equiv0$. Then $\ell_r$ and $\dot V_r(\xi)=\sup_{\nu\in\pi_UD}r_U(\xi)\T\nu$ involve only the rows in $U$. Let $\Zh\in\Kmax$ with $b_0=1$. Deleting the rows in $F$ maps $\Zh$ to a matrix $\Zh_U$ that maps $\persp(C)^{\oplus}$ into $\pi_U\persp(D)$ and whose columns lie in $\spn\pi_U\persp(D)$ (see \cref{prop:dict}(a)). Let the $g_a$ generate the extreme rays of $\pi_U\persp(D)=\cone\{(\pi_U\lambda^k,1),(\pi_U\eta^l,0)\}$, each a positive multiple of some $(\pi_U\lambda^k,1)$ or $(\pi_U\eta^l,0)$, and take $\theta_a$ with $\theta_a\T g_{a'}=\delta_{aa'}$, so that $\theta_a\ge0$ on $\pi_U\persp(D)$. Then $\Zh_U=\sum_ag_au_a\T$ with $u_a=\Zh_U\T\theta_a$, and $u_a\T\varphi=\theta_a\T(\Zh_U\varphi)\ge0$ for $\varphi\in\persp(C)^{\oplus}$, so $u_a\in\persp(C)$. Let $\tilde g_a\in\persp(D)$ be the same positive multiple of $(\lambda^k,1)$ or $(\eta^l,0)$, so that $\pi_U\tilde g_a=g_a$. Then $\Zh'=\sum_a\tilde g_au_a\T$ lies in $\Kmin$, and deleting its rows in $F$ gives $\sum_ag_au_a\T=\Zh_U$. So $\Zh'$ has the same bottom row as $\Zh$, with $b_0=1$, and $\ell_r(\Zh')=\ell_r(\Zh)$. By \cref{prop:dict}(b), $\ell_r(\Zh)\le\Vad_r(C)$, and, taking the supremum over $\Zh$, \cref{prop:dict}(b) gives $\Vaff_r(C)\le \Vad_r(C)$. The reverse inequality always holds.
\end{proof}

Neither this condition nor condition~(iii) of \cref{thm:main} implies the other. The example of \cref{rem:restricted}(a) with $c_l\equiv0$ has $\pi_UD=\Delta_{m_1}$, a simplex, while $D=\Delta_{m_1}\times\Delta_{m_2}$ is not one. Conversely, take $y\in\R^3$, $q=(0,0,1)$, the rows $y_1\ge r_1(\xi)$ and $y_2\ge r_2(\xi)$ in $U$, and the rows $y_3\ge0$, $y_3-y_1\ge0$, $y_3-y_2\ge0$ and $y_3-y_1-y_2\ge0$ in $F$. With weights $\lambda_1,\lambda_2$ on the rows in $U$ and $\mu_1,\dots,\mu_4$ on those in $F$, the equations $B\T\lambda=q$ read $\lambda_1=\mu_2+\mu_4$, $\lambda_2=\mu_3+\mu_4$ and $\mu_1+\mu_2+\mu_3+\mu_4=1$. Thus $D$ is a simplex with four vertices, one for each row in $F$, while $\pi_UD=\conv\{(0,0),(1,0),(0,1),(1,1)\}=[0,1]^2$.

\emph{The covering setting.} Let $H\in\R^{m_0\times n}$ and $q\in\R^n_+$, and consider the rows $Hy\ge r(\xi)$ and $y\ge0$, the latter with right-hand side $0$, as in the covering problems of \citet{ElHousniGoyal2017}. Here $r$ is the right-hand side of the rows $Hy\ge r(\xi)$ only. Let $\mathcal W=\{w\in\R^{m_0}_+ \mid H\T w\le q\}$. The dual set $D=\{(w,v)\ge0 \mid H\T w+v=q\}$ is mapped linearly and bijectively onto $\mathcal W$ by $(w,v)\mapsto w$. Hence $\pi_UD=\mathcal W$, and $\persp(D)$ is simplicial if and only if $\persp(\mathcal W)$ is. For $\pi\in\R^{m_0}$, let $\Phi(\pi)=\min\{q\T y \mid Hy\ge\pi,\ y\ge0\}=\max_{w\in\mathcal W}\pi\T w$, so that $\dot V_r(\xi)=\Phi(r(\xi))$. When $H\ge0$, the next proposition shows that a simplex $\mathcal W$ makes even static rules exact.

\begin{proposition}\label{prop:EHG}
Let $H\ge0$. If $\mathcal W$ is a simplex, then for every affine $r$ and every compact convex set $C$, the best static rule, $\min\{q\T y \mid y\ge0,\ Hy\ge r(\xi)\ \forall\xi\in C\}$, has value $\max_C\dot V_r$.
\end{proposition}

\begin{proof}
We show that $\mathcal W$ is the convex hull of $0$ and of points on the coordinate axes, so that $\Phi$ is a maximum of positive multiples of coordinates, which commutes with the maximum over $C$. Let $I_0=\{i \mid H_{ij}>0$ for some $j$ with $q_j=0\}$ and $T=\{w\ge0 \mid w_i=0\ \forall i\in I_0\}$. A constraint $(H\T w)_j\le q_j$ with $q_j=0$ forces $w_i=0$ whenever $H_{ij}>0$, and the constraints with $q_j>0$ are slack near $0$. It follows that $\mathcal W\subseteq T$ and that $\mathcal W$ coincides with $T$ near $0$, so that $\cone\mathcal W=T$.

Now $0\in\mathcal W$ is a vertex of the simplex $\mathcal W=\conv\{0,u^1,\dots,u^p\}$, so $\cone\mathcal W=\cone\{u^1,\dots,u^p\}$ with the $u^a$ linearly independent. Comparing these extreme rays with those of $T$, we see that each $u^a$ is a positive multiple of some $e_i$, $i\notin I_0$, and that every such $i$ occurs. Since barycentric coordinates are unique, $\mathcal W\cap\R_+u^a=[0,u^a]$. Hence
\[
\mathcal W=\conv\bigl(\{0\}\cup\{\kappa_ie_i \mid i\notin I_0\}\bigr),\qquad \kappa_i=\min_{j:H_{ij}>0}q_j/H_{ij}\in(0,\infty).
\]

Therefore $\Phi(\pi)=\max(0,\max_{i\notin I_0}\kappa_i\pi_i)$. A static $y$ is feasible on $C$ if and only if $y\ge0$ and $Hy\ge\bar r$, with $\bar r_i=\max_Cr_i$. Thus the static value is $\Phi(\bar r)=\max(0,\max_{i\notin I_0}\kappa_i\max_Cr_i)=\max_C\Phi(r(\xi))=\max_C\dot V_r$, using $\kappa_i>0$.
\end{proof}

The rows in $I_0$ are those that a variable of zero cost can cover, and their dual weights vanish on $\mathcal W$. No sign condition on $r$ is needed.

Necessity, which gives the necessity part of \cref{thm:sign}, holds with $q\ge0$ only, so that $H$ may have entries of both signs. The proof of the next proposition adapts the polar witness of \S\ref{app:cones}, with the vertex $0$ of $\mathcal W$ in the role of $\bar\lambda$, since the rows $y\ge0$ keep the right-hand side $0$. As this vertex lies on the boundary of $\mathcal W$, we use polytopes built from slight enlargements of $\persp(\mathcal W)$, and let the enlargement shrink.

\begin{proposition}\label{prop:covnec}
In the covering setting above, with $q\ge0$ and $H$ of any sign, suppose that $\persp(D)$ is not simplicial. Then some polytope $C$ and some affine right-hand side $r$ of the rows $Hy\ge r(\xi)$ have $\dot V_r$ finite on $C$ and $\Vad_r(C)\le1<\Vaff_r(C)$.
\end{proposition}
Since $(0,q)\in D$, we have $\dot V_r\ge0$ in this setting, and the gap is placed at the level $1$ rather than $0$.

\begin{proof}
Write $\Gamma=\persp(D)$, with coordinates $(w,v,t)$. Let $\Pi(w,v,t)=(w,t)$. Since $v=tq-H\T w$ on $\spn\Gamma$, $\Pi$ is injective there, and $\Pi(\Gamma)=\Gamma_U:=\{(w,t)\ge0 \mid H\T w\le tq\}=\persp(\mathcal W)$. In particular, $\Gamma_U$ is pointed and not simplicial, and $p=(0,1)\in\Gamma_U$ because $0\in\mathcal W$.

\emph{Step 1: a decomposition read off a feasible affine rule.} For a polytope $C\subset\R^d$, identify an affine function on $\R^d$ with its coefficient vector in $\R^{1+d}$. Then $\persp(C)^{\oplus}$ is the cone of affine functions that are nonnegative on $C$, and $e_0=(1,0,\dots,0)$ is the constant function $1$. Let $M_r$ map $g=(w,v,t)\in\spn\Gamma$ to the affine function $t-\sum_iw_ir_i$. Evaluated at the generators $(\lambda^k,1)$ and $(\eta^l,0)$ of $\Gamma$, the inclusion $M_r(\Gamma)\subseteq\persp(C)^{\oplus}$ says that $\dot V_r\le1$ on $C$, finiteness included. Suppose now that $\Vaff_r(C)\le1$. Then \cref{lem:vertexLP} gives an affine rule $y$ with $y\ge0$, $Hy\ge r$ and $q\T y\le1$ on $C$. Every $g=(w,v,t)\in\spn\Gamma$ satisfies $H\T w+v=tq$, hence $t\,q\T y=w\T Hy+v\T y$, and therefore
\[
M_r(g)=t-w\T r=t\,(1-q\T y)+\textstyle\sum_iw_i\,(Hy-r)_i+\sum_jv_j\,y_j,
\]
an identity between affine functions on $\R^d$. The affine functions $1-q\T y$, $(Hy-r)_i$ and $y_j$ lie in $\persp(C)^{\oplus}$, and the coordinates $t$, $w_i$ and $v_j$ are nonnegative on $\Gamma$.

\emph{Step 2: the polytopes and the right-hand side.} Below, $d$ denotes $\dim E_0$, which will be the dimension of the uncertainty sets $C_\varepsilon$, and each $r_i$ is the coefficient vector of an affine function. The cone $\Gamma_U$ itself cannot serve as the dual of a perspective cone, because $p$ lies on its boundary, so we enlarge it slightly. We choose $r$ so that $M_r$ is $\Pi$ in suitable coordinates, and polytopes $C_\varepsilon$ whose perspective cones have as duals enlargements $\Gamma_\varepsilon$ of $\Gamma_U$. Let $E=\spn\Gamma_U$ and $E_0=E\cap\{t=0\}$, so that $E=E_0\oplus\R p$. Fix a basis $f_1,\dots,f_d$ of $E_0$, and put $\Gamma_\varepsilon=\Gamma_U+\cone\{p\pm\varepsilon f_j \mid j\le d\}$. Since $p\in\Gamma_U$, these cones decrease as $\varepsilon$ decreases. For small $\varepsilon$ they are pointed (take a linear $\chi$ positive on $\Gamma_U\setminus\{0\}$; then $\chi(p\pm\varepsilon f_j)>0$), and they contain $p$ in their interior relative to $E$. Let $J:E\to\R^{1+d}$ be the isomorphism with $J(p)=e_0$ and $J(f_j)=e_j$. The dual of the pointed cone $J\Gamma_\varepsilon$, which contains $e_0$ in its interior, is $\persp(C_\varepsilon)$ for a polytope $C_\varepsilon\subset\R^d$, and $\persp(C_\varepsilon)^{\oplus}=J\Gamma_\varepsilon$. For $g\in\spn\Gamma$, $\Pi(g)-t(g)p$ lies in $E_0$, so $J\Pi(g)=t(g)e_0+\sum_iw_i(g)J'(e_i)$ for any linear $J':\R^{m_0}\to\R^{1+d}$ with $J'(x)=J(x,0)$ whenever $(x,0)\in E$. Put $r_i=-J'(e_i)$, which does not depend on $\varepsilon$. Then $M_r=J\circ\Pi$ on $\spn\Gamma$ and $M_r(\Gamma)=J\Gamma_U\subseteq\persp(C_\varepsilon)^{\oplus}$. By Step~1, $\dot V_r$ is finite on $C_\varepsilon$ and $\Vad_r(C_\varepsilon)\le1$.

\emph{Step 3: the gap.} Suppose that $\Vaff_r(C_\varepsilon)\le1$ for arbitrarily small $\varepsilon$. We pass to the limit in the identity of Step~1. Let $\varphi_a$, $a\in A$, be those coordinates among $t$, $w_i$ and $v_j$ that do not vanish on $\Gamma$; the others vanish on $\spn\Gamma$. Since $M_r=J\circ\Pi$ on $\spn\Gamma$ and $J$ is injective, applying $J^{-1}$ to the identity of Step~1 for $C=C_\varepsilon$ gives $\Pi(g)=\sum_a\varphi_a(g)h^\varepsilon_a$ for $g\in\spn\Gamma$, where each $h^\varepsilon_a$ is the image under $J^{-1}$ of an element of $\persp(C_\varepsilon)^{\oplus}=J\Gamma_\varepsilon$, so that $h^\varepsilon_a\in\Gamma_\varepsilon$. Let $\bar g=(\bar\lambda,1)$ with $\bar\lambda\in\relint D$. Each $\varphi_a$ is positive at $\bar g$. This is clear for $t$. Any other $\varphi_a$ is a coordinate of $(w,v)$ that is positive at a generator of $\Gamma$, hence at some $\lambda'\in D$ (if it is positive at $\eta\in\rec D$, take $\lambda'=\bar\lambda+\eta$). It is then positive at $\bar\lambda$, for otherwise $\bar\lambda+\delta(\bar\lambda-\lambda')$, which lies in $D$ for small $\delta>0$, would have a negative coordinate. Fix $\varepsilon_0$ as above and a linear $\chi$ with $\chi\ge\|\cdot\|$ on $\Gamma_{\varepsilon_0}$. For $\varepsilon\le\varepsilon_0$, $\chi(\Pi(\bar g))=\sum_a\varphi_a(\bar g)\chi(h^\varepsilon_a)\ge\min_a\varphi_a(\bar g)\sum_a\|h^\varepsilon_a\|$, so the $h^\varepsilon_a$ are bounded. Along a subsequence, $h^\varepsilon_a\to h_a\in\bigcap_\varepsilon\Gamma_\varepsilon$, and this intersection is $\Gamma_U+\R_+p=\Gamma_U$ by the same bound applied to the terms in the definition of $\Gamma_\varepsilon$. Hence every $g\in\Gamma$ satisfies $g=\sum_a\varphi_a(g)\,\Pi^{-1}(h_a)$ with $\Pi^{-1}(h_a)\in\Gamma$, and $\Gamma$ is simplicial by \cref{lem:identity}, a contradiction. Therefore $\Vaff_r(C_\varepsilon)>1$ for all small $\varepsilon$.
\end{proof}

Together with \cref{thm:main}, \cref{prop:covnec} shows that, for bounded $\mathcal W$, affine rules are exact for every compact convex set (equivalently, for every polytope) and every affine $r$ if and only if $\mathcal W$ is a simplex. When $H\ge0$, this is also the condition under which static rules are exact. Sufficiency is \cref{prop:EHG}, and necessity follows because static rules are affine.

\emph{Signs and the square.} We end with the example that follows \cref{thm:sign}. For the rows $y_i\ge r_i(\xi)$ and $y_i\ge0$ ($i=1,2$), with $q=(1,1)$, we have $\mathcal W=[0,1]^2$, $\persp(D)$ is not simplicial, and $\dot V_r=r_1^++r_2^+$. Affine rules are exact when $r\ge0$ and on every parallelogram, but not on some pentagon.
\begin{itemize}
\item If $r\ge0$ on $C$, the rule $y=r$ is feasible and costs $r_1+r_2=\dot V_r$, so affine rules are exact on $C$. \cref{prop:covnec} therefore needs right-hand sides of both signs.
\item For $r(\xi)=\xi$ on $C=\conv\{(1,0),(0,1),(-1,0),(0,-1),(1,-1)\}$, $\dot V_r$ takes the values $1,1,0,0,1$ at these vertices, so $\Vad_r(C)=1$. The rule $y_1=\frac12+\frac12\xi_1-\frac14\xi_2$, $y_2=\frac34-\frac12\xi_1+\frac14\xi_2$ is feasible at the five vertices with cost $\frac54$. The configuration with $\lambda=(\frac34,\frac12,\frac14,\frac12)$ on the rows $y_1\ge\xi_1$, $y_2\ge\xi_2$, $y_1\ge0$, $y_2\ge0$, scenarios $(1,0),(0,1),(-1,0),(1,-1)$ and $\bar\xi=(\frac12,0)$ satisfies~\eqref{eq:coupling}, since $\frac34(1,0)+\frac14(-1,0)=(\frac12,0)=\frac12(0,1)+\frac12(1,-1)$, and its value is $\frac54$. By \cref{lem:vertexLP,lem:weak}, $\Vaff_r(C)=\frac54$.
\item On a parallelogram $C$, with vertices $v_1,\dots,v_4$ in cyclic order, affine rules are exact for every $r$. Let $\bar V=\Vad_r(C)$. A rule of cost at most $\bar V$ exists if and only if some affine $y_1$ satisfies $\max(r_1,0)\le y_1\le\min(\bar V-r_2,\bar V)$ on $C$ (then take $y_2=\bar V-y_1$), and it suffices to check the vertices. Write $\alpha_j=r_1(v_j)$, $\beta_j=\bar V-r_2(v_j)$, $L_j=\alpha_j^+$ and $U_j=\min(\beta_j,\bar V)$, so that $0\le L_j\le U_j$. Since $v_1+v_3=v_2+v_4$, the vertex values of affine functions are the vectors $z$ with $z_1+z_3=z_2+z_4$, and $\alpha$ and $\beta$ satisfy this relation. Such a $z$ with $L\le z\le U$ exists if and only if the intervals $[L_1+L_3,U_1+U_3]$ and $[L_2+L_4,U_2+U_4]$ meet, that is, if and only if $L_1+L_3\le U_2+U_4$ and $L_2+L_4\le U_1+U_3$. We prove the first inequality by cases. If $\alpha_1,\alpha_3\ge0$, then $L_1+L_3=\alpha_2+\alpha_4\le L_2+L_4\le U_2+U_4$. If $\alpha_1,\alpha_3\le0$, the left side is $0$. If, say, $\alpha_1>0\ge\alpha_3$, the left side is $\alpha_1\le U_1\le\bar V$, which is at most $U_2+U_4$ if $U_2=\bar V$ or $U_4=\bar V$, and otherwise $U_2+U_4=\beta_2+\beta_4=\beta_1+\beta_3\ge U_1+U_3\ge L_1+L_3$. The second inequality is symmetric.
\end{itemize}
Thus the unit square, which detects every failure in \cref{thm:main}, does not detect this one, and parallelograms show that \cref{thm:fixed} has no counterpart under fixed sign constraints.

\subsection{Partition-based affine policies}\label{app:partitions}
For stochastic programs, a partition-based lower bound is exact if and only if the partition refines, almost surely, the normal-fan cells \citep[Thm.~3]{ForcierLeclere2022}. For partition-based affine policies, we show that no partition plays this role unless one affine rule attains the fully adaptive value on the whole set.

Let $\Xi\subset\R^d$ be compact and convex with nonempty interior, let $\dot V_r$ be finite on $\Xi$, and let $\bar V=\max_\Xi \dot V_r$. A partition of $\Xi$ is a finite family of nonempty, pairwise disjoint sets, called cells, covering $\Xi$. A partition-based affine policy uses one affine rule on each cell of a partition of $\Xi$. It extends finite adaptability \citep{BertsimasCaramanis2010}, which uses constant decisions on the cells. We call a cell $Q$ \emph{$\bar V$-good} if some affine rule feasible on $Q$ has $q\T y\le\bar V$ on $Q$. A partition-based affine policy attains the fully adaptive value $\bar V$ if and only if each cell is $\bar V$-good. A partition is \emph{adapted} if all its cells are $\bar V$-good, and $\mathcal Q$ \emph{refines} $\cR$ if every cell of $\mathcal Q$ lies in a cell of $\cR$.

\begin{proposition}\label{prop:partition}
The following are equivalent: (i) there is a partition $\tilde\cR$ of $\Xi$ such that, for every partition $\mathcal Q$, $\mathcal Q$ is adapted if and only if $\mathcal Q$ refines $\tilde\cR$; (ii) $\Xi$ is $\bar V$-good, that is, $\Vaff_r(\Xi)=\Vad_r(\Xi)$, since the infimum in~\eqref{eq:Vaff} is attained (see \cref{prop:strong}). In that case $\tilde\cR=\{\Xi\}$.
\end{proposition}

\begin{proof}
(ii)$\Rightarrow$(i) holds with $\tilde\cR=\{\Xi\}$, since the rule for $\Xi$ serves every cell.

(i)$\Rightarrow$(ii). We build, for any two points of $\Xi$, an adapted partition in which they share a cell, made of a simplex through the two points and of pieces of the sets $\Xi_J$ below, on which basic solutions are feasible. We may assume $\operatorname{rank}B=n$. Otherwise, we restrict $y$ to $(\ker B)^\perp$, which contains $q$, and this changes neither $D$, nor $\dot V_r$, nor the costs and feasibility of affine rules. For a basis $J$ with $B_J$ invertible and $B_J^{-\top}q\ge0$, the rule $y^J=B_J^{-1}r_J$ has cost $(B_J^{-\top}q)\T r_J\le \dot V_r$. It is feasible on $\Xi_J=\{\xi\in\Xi \mid By^J(\xi)\ge r(\xi)\}$, so $\Xi_J$ is $\bar V$-good. The sets $\Xi_J$ cover $\Xi$, since at each $\xi$ the simplex method on the dual LP ends at a basis that is both primal and dual feasible.

\emph{Any two points share a cell of $\tilde\cR$.} Let $\xi\neq\xi'$ be points of $\Xi$. Choose a $d$-simplex $\Sigma\subseteq\Xi$ with $\xi$ and $\xi'$ among its vertices, whose other vertices are generic points of $\interior\Xi$. By interpolation, $\Sigma$ is $\bar V$-good. Order the bases as $J_1,J_2,\dots$ and take the cells $\Sigma$ and $\Xi_{J_l}\setminus(\Sigma\cup\Xi_{J_1}\cup\dots\cup\Xi_{J_{l-1}})$, keeping only the nonempty ones. These form an adapted partition, which by~(i) refines $\tilde\cR$, so the cell $\Sigma$, which contains $\xi$ and $\xi'$, lies in one cell of $\tilde\cR$. Since $\xi$ and $\xi'$ were arbitrary, $\tilde\cR=\{\Xi\}$, which refines itself and is therefore adapted.
\end{proof}

By \cref{thm:main}, condition~(ii) fails on $\Xi=[0,1]^2$ for some $r$ whenever $\persp(D)$ is not simplicial, and then no partition plays the role of the normal-fan cells.

\paragraph{Closed subdivisions}
The same conclusion holds for closed convex cells, the natural setting for piecewise affine policies. A \emph{closed subdivision} of $\Xi$ is a finite family of closed convex sets with nonempty, pairwise disjoint interiors whose union is $\Xi$. Adaptedness and refinement are defined as for partitions.

\begin{proposition}\label{prop:subdiv}
In the setting of \cref{prop:partition}, the following are equivalent:
\begin{enumerate}
\item[(i)] there is a closed subdivision $\tilde\cR$ of $\Xi$ such that, for every closed subdivision $\mathcal Q$, $\mathcal Q$ is adapted if and only if $\mathcal Q$ refines $\tilde\cR$;
\item[(ii)] $\Xi$ is $\bar V$-good.
\end{enumerate}
In that case $\tilde\cR=\{\Xi\}$.
\end{proposition}

\begin{proof}
(ii)$\Rightarrow$(i) is as before. For (i)$\Rightarrow$(ii), we follow the proof of \cref{prop:partition}, and obtain closed convex cells by cutting $\Xi$ along a hyperplane arrangement. Assume $\operatorname{rank}B=n$, and let $\Xi_J=\Xi\cap P_J$ with $P_J=\{\xi \mid By^J(\xi)\ge r(\xi)\}$, as in the proof of \cref{prop:partition}.

\emph{Step 1: every $d$-simplex $\Sigma\subseteq\Xi$ is a cell of some adapted closed subdivision.} Let $\mathcal A$ be the arrangement formed by:
\begin{itemize}
\item the facet hyperplanes of $\Sigma$;
\item the hyperplanes $\{\xi \mid B_iy^J(\xi)=r_i(\xi)\}$ bounding the polyhedra $P_J$, for those $i,J$ for which $B_iy^J(\xi)-r_i(\xi)$ is not constant in $\xi$.
\end{itemize}
Each closed cell $G$ of $\mathcal A$ lies on one side of each of these hyperplanes. Hence $G\subseteq\Sigma$ or $\interior G\cap\Sigma=\emptyset$, and, for each $J$, $G\subseteq P_J$ or $\interior G\cap P_J=\emptyset$.

Take the cells $\Sigma$ and $G\cap\Xi$ for those $G$ with $\interior G\cap\Sigma=\emptyset$ and $\interior(G\cap\Xi)\neq\emptyset$. They are closed and convex, with nonempty, pairwise disjoint interiors. Each $G\cap\Xi$ lies in some $\Xi_J$, for otherwise $\interior G\cap P_J=\emptyset$ for all $J$, whereas $\emptyset\neq\interior(G\cap\Xi)\subseteq\Xi\subseteq\bigcup_JP_J$, since the basis cells cover $\Xi$. All cells are therefore $\bar V$-good.

Their union is closed and contains every point of $\interior\Xi$ that lies off the hyperplanes. This set is dense in $\Xi$, because $\Xi=\mathrm{cl}\,\interior\Xi$, so the union is $\Xi$.

\emph{Step 2: $\tilde\cR=\{\Xi\}$.} Let $R_1,R_2\in\tilde\cR$, $\xi\in\interior R_1$ and $\xi'\in\interior R_2$. The segment $[\xi,\xi']$ lies in the open convex set $\interior\Xi$, so there is a $d$-simplex $\Sigma\subseteq\Xi$ with $\xi,\xi'\in\interior\Sigma$ (take a thin simplex around a slight extension of the segment). By Step~1 and~(i), $\Sigma$ lies in a cell $R$ of $\tilde\cR$. Then $\interior R$ meets both $\interior R_1$ and $\interior R_2$, so $R_1=R=R_2$. Hence $\tilde\cR=\{\Xi\}$, which refines itself and is therefore adapted.
\end{proof}

\subsection{Normal-fan data do not decide exactness}\label{app:normalfan}

The next example shows that the normal-fan data, which decide exactness for stochastic programs \citep{ForcierLeclere2022}, do not decide it for affine rules.

\begin{appexample}[normal-fan data do not decide exactness]\label{ex:normalfan}
We call \emph{normal-fan data} of an instance the tuple $(D,\Xi,\bar V,\arg\max_\Xi \dot V_r)$ together with the cells $\{\xi\in\Xi \mid r(\xi)\T\lambda^k=\dot V_r(\xi)\}$ of the vertices $\lambda^k$ of $D$. Take the rows $y_i\ge r_i(\xi)$ and $y_i\ge0$ ($i=1,2,3$), $q=\one$ and $\Xi=[0,1]^2$, with
\[
r_1=\xi_1+\xi_2-1,\quad r_2=\theta(\xi_2-\xi_1),\quad r_3=\tfrac12+\theta(1-\xi_2),
\]
and $\theta\in(0,1)$. Here $D\cong[0,1]^3$, and every vertex of $D$ has exactly $n=3$ positive coordinates, so the instance is dual nondegenerate and each vertex corresponds to a single basis. For every $\theta$, $r_3>0$ on $\Xi$, and the nonempty cells are the four triangles cut out by the two diagonals. Also $\bar V=\frac32$, attained only at $(1,1)$, so the normal-fan data do not depend on $\theta$. Yet $\Vaff_r(\Xi)=\max(\frac32,1+\theta)$ (certificate below), so affine rules are exact on $\Xi$ if and only if $\theta\le\frac12$.
\end{appexample}

\emph{Certificate.} We check the normal-fan data, then bound $\Vaff_r(\Xi)$ from both sides. Number the rows $y_i\ge r_i$ as $1,2,3$ and the rows $y_i\ge0$ as $4,5,6$. Then $D=\{\lambda\ge0 \mid \lambda_i+\lambda_{i+3}=1\}$ is a cube, $\operatorname{rank}B=3$, and every vertex has exactly three positive coordinates. At the vertices $(0,0),(1,0),(0,1),(1,1)$, $\dot V_r$ takes the values $\frac12+\theta,\frac12+\theta,\frac12+\theta,\frac32$. Since $\theta<1$ and $\dot V_r$ is convex, $\bar V=\frac32$ is attained only at $(1,1)$. Since $r_3>0$, the nonempty cells are the sign patterns of $r_1$ and $r_2$.
\begin{itemize}
\item \emph{Upper bound.} Let $\beta=\min(\theta,\frac12)$, $y_1=\frac12(\xi_1+\xi_2)$, $y_2=\beta(1-\xi_1)+(\theta-\beta)\xi_2$ and $y_3=r_3$. At the four vertices, $y_1=(0,\frac12,\frac12,1)\ge\max(r_1,0)=(0,0,0,1)$ and $y_2=(\beta,0,\theta,\theta-\beta)\ge\max(r_2,0)=(0,0,\theta,0)$. The costs are $\frac12+\theta+\beta$, $1+\theta$, $1+\theta$ and $\frac32+\theta-\beta$. Their maximum is $\max(\frac32,1+\theta)$.
\item \emph{Lower bound} ($\theta\ge\frac12$). Take $\bar\xi=(\frac12,\frac12)$, $\lambda=(\frac12,\frac12,1,\frac12,\frac12,0)\in D$, $\zeta_1=(1,1)$, $\zeta_4=(0,0)$, $\zeta_2=(0,1)$, $\zeta_5=(1,0)$ and $\zeta_3=\bar\xi$. Rows $1$ and $4$ contribute $\frac12e_1[(\frac12,\frac12)+(-\frac12,-\frac12)]=0$ to the coupling, rows $2$ and $5$ contribute $\frac12e_2[(-\frac12,\frac12)+(\frac12,-\frac12)]=0$, and row $3$ contributes $0$. The value is $\frac12\cdot1+\frac12\theta+(\frac12+\frac12\theta)=1+\theta$.
\end{itemize}
With \cref{lem:vertexLP} ($\Vaff_r\ge\bar V=\frac32$), this gives $\Vaff_r(\Xi)=\max(\frac32,1+\theta)$.

\subsection{Certificate for \texorpdfstring{\cref{ex:segment}}{Example~\ref{ex:segment}}}\label{app:cert}

We certify the claims of \cref{ex:segment}.

\emph{With sign rows.} The rows are $y_i\ge\xi_i$ ($i\le3$), $\sum_iy_i\ge-1$ and $y_i\ge0$ ($i\le3$), with $q=\one$ and $C=\conv\{\pm e_i\}\subset\R^3$. Since $y\ge0$ implies the fourth row, $\dot V_r(\xi)=\sum_i\xi_i^+$ and $\Vad_r(C)=1$.
\begin{itemize}
\item \emph{Upper bound.} The rule $y_i(\xi)=\frac12+\frac12\xi_i-\frac14\sum_{k\neq i}\xi_k$ gives $y_i=1$ and $y_k=\frac14$ ($k\ne i$) at $e_i$, and $y_i=0$ and $y_k=\frac34$ at $-e_i$. It is feasible at the six vertices, with cost $\frac32$ at each.
\item \emph{Lower bound.} Put weight $\frac12$ on each row $y_i\ge\xi_i$, with scenario $e_i$, and on each row $y_i\ge0$, with scenario $-e_i$. Put weight $0$ on the fourth row, and take $\bar\xi=0$. Then $B\T\lambda=\one$, the two rows on $y_i$ contribute $\frac12e_i(e_i-0)\T+\frac12e_i(-e_i-0)\T=0$ to the coupling, and the value is $\frac32$.
\end{itemize}
By \cref{lem:vertexLP,lem:weak}, $\Vaff_r(C)=\frac32$.

\emph{Without sign rows.} Then $D$ is a segment, $\dot V_r(\xi)=\sum_i\xi_i$ on $C$ (since $\sum_i\xi_i\ge-1$ on $C$), and \cref{thm:main} gives $\Vaff_r(C)=\Vad_r(C)=1$.

\emph{The square pyramid.} For $n=2$, number the rows $y_1\ge r_1$, $y_2\ge r_2$, $y_1+y_2\ge r_3$, $y_1\ge0$, $y_2\ge0$. The equation $B\T\lambda=\one$ reads $\lambda_1+\lambda_3+\lambda_4=\lambda_2+\lambda_3+\lambda_5=1$. The vertices of $D$ are $e_3$ and the four points with $\lambda_3=0$, so $D$ is a square pyramid.

\subsection{Proof of \texorpdfstring{\cref{lem:moment}}{Lemma~\ref{lem:moment}}, and attainment in \texorpdfstring{\cref{thm:ms}}{Theorem~\ref{thm:ms}}}\label{app:moment}

\begin{proof}[Proof of \cref{lem:moment}]
If $\tau\ge f$ is affine, then $\E_Pf\le\E_P\tau=\tau(\mu)$, so the supremum, which we denote by $g(\mu)$, is at most the infimum.
Let $G=\conv\{(\xi,f(\xi)) \mid \xi\in\Xi\}$, which is compact and convex.
For $P\in\cP(\Xi,\mu)$, the point $(\mu,\E_Pf)$ is the mean of the image of $P$ under $\xi\mapsto(\xi,f(\xi))$, so it lies in $G$, and every point of $G$ has this form for some finitely supported $P$.
Hence $g(\mu)=\max\{t \mid (\mu,t)\in G\}$, and $g$ is concave and finite on $\Xi$, with $g\ge f$.
For $\varepsilon>0$, the point $(\mu,g(\mu)+\varepsilon)$ is not in $G$, so some $(a,c,\beta)$ satisfies $a\T\xi+ct\le\beta$ on $G$ and $a\T\mu+c(g(\mu)+\varepsilon)>\beta$.
Since $(\mu,g(\mu))\in G$, we get $c>0$, and $\tau(\xi)=(\beta-a\T\xi)/c$ is an affine majorant of $f$ with $\tau(\mu)<g(\mu)+\varepsilon$.
This proves the identity.
If $\mu\in\relint\Xi$, the concave function $g$ has a supergradient at $\mu$ \citep[Thm.~23.4]{Rockafellar1970}, that is, an affine $\tau\ge g\ge f$ on $\Xi$ with $\tau(\mu)=g(\mu)$.
If $\Xi=\conv\{v_1,\dots,v_N\}$, the measures $\sum_j\alpha_j\delta_{v_j}$ lie in $\cP(\Xi,\mu)$, so $g(\mu)$ is at least the maximum.
The LP is feasible and bounded, with dual $\min\{\tau(\mu) \mid \tau(v_j)\ge f(v_j)\ \forall j\}$, and by convexity $\tau\ge f$ at the $v_j$ if and only if $\tau\ge f$ on $\Xi$.
Strong LP duality closes the chain, and the minimum is attained.
\end{proof}

On a set $\Xi$ that is not a polytope, the infimum in \cref{thm:ms} need not be attained at a mean on the relative boundary. Take the rows $y\ge\pm\xi_2$ and $q=1$, so that $D$ is a segment, the unit disc $\Xi\subset\R^2$ and $\mu=(1,0)$, an extreme point of $\Xi$, so that $\rho_r(\Xi,\mu)=\dot V_r(\mu)=0$. For $\varepsilon>0$, the rule $y=\varepsilon+(1-\xi_1)/(2\varepsilon)$ is feasible, because $\xi_2^2\le2(1-\xi_1)$ on $\Xi$, and costs $\varepsilon$ at $\mu$. But an affine $y\ge|\xi_2|$ on $\Xi$ with $y(\mu)=0$ would be nonnegative on the disc and vanish at $\mu$, hence be a multiple of $1-\xi_1$, which is smaller than $|\xi_2|$ on the unit circle near $\mu$.
 \fi


\begin{thebibliography}{34}
\expandafter\ifx\csname natexlab\endcsname\relax\def\natexlab#1{#1}\fi
\providecommand{\url}[1]{\texttt{#1}}
\providecommand{\href}[2]{#2}
\providecommand{\path}[1]{#1}
\providecommand{\DOIprefix}{doi:}
\providecommand{\ArXivprefix}{arXiv:}
\providecommand{\URLprefix}{URL: }
\providecommand{\Pubmedprefix}{pmid:}
\providecommand{\doi}[1]{\href{http://dx.doi.org/#1}{\path{#1}}}
\providecommand{\Pubmed}[1]{\href{pmid:#1}{\path{#1}}}
\providecommand{\bibinfo}[2]{#2}
\ifx\xfnm\relax \def\xfnm[#1]{\unskip,\space#1}\fi
\bibitem[{Ardestani-Jaafari and Delage(2016)}]{ArdestaniJaafariDelage2016}
\bibinfo{author}{Ardestani-Jaafari, A.}, \bibinfo{author}{Delage, E.},
  \bibinfo{year}{2016}.
\newblock \bibinfo{title}{Robust optimization of sums of piecewise linear
  functions with application to inventory problems}.
\newblock \bibinfo{journal}{Operations Research} \bibinfo{volume}{64},
  \bibinfo{pages}{474--494}.
\newblock \DOIprefix\doi{10.1287/opre.2016.1483}.
\bibitem[{Ardestani-Jaafari and Delage(2021)}]{ArdestaniJaafariDelage2021}
\bibinfo{author}{Ardestani-Jaafari, A.}, \bibinfo{author}{Delage, E.},
  \bibinfo{year}{2021}.
\newblock \bibinfo{title}{Linearized robust counterparts of two-stage robust
  optimization problems with applications in operations management}.
\newblock \bibinfo{journal}{INFORMS Journal on Computing} \bibinfo{volume}{33},
  \bibinfo{pages}{1138--1161}.
\newblock \DOIprefix\doi{10.1287/ijoc.2020.0959}.
\bibitem[{Aubrun et~al.(2021)Aubrun, Lami, Palazuelos and
  Pl{\'a}vala}]{AubrunLamiPalazuelosPlavala2021}
\bibinfo{author}{Aubrun, G.}, \bibinfo{author}{Lami, L.},
  \bibinfo{author}{Palazuelos, C.}, \bibinfo{author}{Pl{\'a}vala, M.},
  \bibinfo{year}{2021}.
\newblock \bibinfo{title}{Entangleability of cones}.
\newblock \bibinfo{journal}{Geometric and Functional Analysis}
  \bibinfo{volume}{31}, \bibinfo{pages}{181--205}.
\newblock \DOIprefix\doi{10.1007/s00039-021-00565-5}.
\bibitem[{Barker(1976)}]{Barker1976}
\bibinfo{author}{Barker, G.P.}, \bibinfo{year}{1976}.
\newblock \bibinfo{title}{Monotone norms and tensor products}.
\newblock \bibinfo{journal}{Linear and Multilinear Algebra}
  \bibinfo{volume}{4}, \bibinfo{pages}{191--199}.
\newblock \DOIprefix\doi{10.1080/03081087608817150}.
\bibitem[{Barker(1981)}]{Barker1981}
\bibinfo{author}{Barker, G.P.}, \bibinfo{year}{1981}.
\newblock \bibinfo{title}{Theory of cones}.
\newblock \bibinfo{journal}{Linear Algebra and its Applications}
  \bibinfo{volume}{39}, \bibinfo{pages}{263--291}.
\newblock \DOIprefix\doi{10.1016/0024-3795(81)90310-4}.
\bibitem[{Barker and Loewy(1975)}]{BarkerLoewy1975}
\bibinfo{author}{Barker, G.P.}, \bibinfo{author}{Loewy, R.},
  \bibinfo{year}{1975}.
\newblock \bibinfo{title}{The structure of cones of matrices}.
\newblock \bibinfo{journal}{Linear Algebra and its Applications}
  \bibinfo{volume}{12}, \bibinfo{pages}{87--94}.
\newblock \DOIprefix\doi{10.1016/0024-3795(75)90130-5}.
\bibitem[{Barnum et~al.(2007)Barnum, Barrett, Leifer and
  Wilce}]{BarnumBarrettLeiferWilce2007}
\bibinfo{author}{Barnum, H.}, \bibinfo{author}{Barrett, J.},
  \bibinfo{author}{Leifer, M.}, \bibinfo{author}{Wilce, A.},
  \bibinfo{year}{2007}.
\newblock \bibinfo{title}{Generalized no-broadcasting theorem}.
\newblock \bibinfo{journal}{Physical Review Letters} \bibinfo{volume}{99},
  \bibinfo{pages}{240501}.
\newblock \DOIprefix\doi{10.1103/PhysRevLett.99.240501}.
\bibitem[{Ben-Ameur et~al.(2018)Ben-Ameur, Ouorou, Wang and
  {\.Z}otkiewicz}]{BenAmeurOuorouWangZotkiewicz2018}
\bibinfo{author}{Ben-Ameur, W.}, \bibinfo{author}{Ouorou, A.},
  \bibinfo{author}{Wang, G.}, \bibinfo{author}{{\.Z}otkiewicz, M.},
  \bibinfo{year}{2018}.
\newblock \bibinfo{title}{Multipolar robust optimization}.
\newblock \bibinfo{journal}{EURO Journal on Computational Optimization}
  \bibinfo{volume}{6}, \bibinfo{pages}{395--434}.
\newblock \DOIprefix\doi{10.1007/s13675-017-0092-4}.
\bibitem[{Ben-Tal et~al.(2004)Ben-Tal, Goryashko, Guslitzer and
  Nemirovski}]{BenTalGoryashkoGuslitzerNemirovski2004}
\bibinfo{author}{Ben-Tal, A.}, \bibinfo{author}{Goryashko, A.},
  \bibinfo{author}{Guslitzer, E.}, \bibinfo{author}{Nemirovski, A.},
  \bibinfo{year}{2004}.
\newblock \bibinfo{title}{Adjustable robust solutions of uncertain linear
  programs}.
\newblock \bibinfo{journal}{Mathematical Programming} \bibinfo{volume}{99},
  \bibinfo{pages}{351--376}.
\newblock \DOIprefix\doi{10.1007/s10107-003-0454-y}.
\bibitem[{Bertsimas and Caramanis(2010)}]{BertsimasCaramanis2010}
\bibinfo{author}{Bertsimas, D.}, \bibinfo{author}{Caramanis, C.},
  \bibinfo{year}{2010}.
\newblock \bibinfo{title}{Finite adaptability in multistage linear
  optimization}.
\newblock \bibinfo{journal}{IEEE Transactions on Automatic Control}
  \bibinfo{volume}{55}, \bibinfo{pages}{2751--2766}.
\newblock \DOIprefix\doi{10.1109/TAC.2010.2049764}.
\bibitem[{Bertsimas and Goyal(2012)}]{BertsimasGoyal2012}
\bibinfo{author}{Bertsimas, D.}, \bibinfo{author}{Goyal, V.},
  \bibinfo{year}{2012}.
\newblock \bibinfo{title}{On the power and limitations of affine policies in
  two-stage adaptive optimization}.
\newblock \bibinfo{journal}{Mathematical Programming} \bibinfo{volume}{134},
  \bibinfo{pages}{491--531}.
\newblock \DOIprefix\doi{10.1007/s10107-011-0444-4}.
\bibitem[{Bertsimas et~al.(2015)Bertsimas, Goyal and Lu}]{BertsimasGoyalLu2015}
\bibinfo{author}{Bertsimas, D.}, \bibinfo{author}{Goyal, V.},
  \bibinfo{author}{Lu, B.Y.}, \bibinfo{year}{2015}.
\newblock \bibinfo{title}{A tight characterization of the performance of static
  solutions in two-stage adjustable robust linear optimization}.
\newblock \bibinfo{journal}{Mathematical Programming} \bibinfo{volume}{150},
  \bibinfo{pages}{281--319}.
\newblock \DOIprefix\doi{10.1007/s10107-014-0768-y}.
\bibitem[{Bertsimas and de~Ruiter(2016)}]{BertsimasDeRuiter2016}
\bibinfo{author}{Bertsimas, D.}, \bibinfo{author}{de~Ruiter, F.J.C.T.},
  \bibinfo{year}{2016}.
\newblock \bibinfo{title}{Duality in two-stage adaptive linear optimization:
  Faster computation and stronger bounds}.
\newblock \bibinfo{journal}{INFORMS Journal on Computing} \bibinfo{volume}{28},
  \bibinfo{pages}{500--511}.
\newblock \DOIprefix\doi{10.1287/ijoc.2016.0689}.
\bibitem[{Bertsimas et~al.(2019)Bertsimas, Sim and
  Zhang}]{BertsimasSimZhang2019}
\bibinfo{author}{Bertsimas, D.}, \bibinfo{author}{Sim, M.},
  \bibinfo{author}{Zhang, M.}, \bibinfo{year}{2019}.
\newblock \bibinfo{title}{Adaptive distributionally robust optimization}.
\newblock \bibinfo{journal}{Management Science} \bibinfo{volume}{65},
  \bibinfo{pages}{604--618}.
\newblock \DOIprefix\doi{10.1287/mnsc.2017.2952}.
\bibitem[{Chen(2026)}]{Chen2026SSRN}
\bibinfo{author}{Chen, Y.}, \bibinfo{year}{2026}.
\newblock \bibinfo{title}{On the optimality of affine decision rules in
  two-stage adaptive robust optimization beyond simplex uncertainty sets}.
\newblock \bibinfo{howpublished}{SSRN preprint}.
\newblock \DOIprefix\doi{10.2139/ssrn.7416838}.
\bibitem[{Davarnia et~al.(2017)Davarnia, Richard and
  Tawarmalani}]{DavarniaRichardTawarmalani2017}
\bibinfo{author}{Davarnia, D.}, \bibinfo{author}{Richard, J.P.P.},
  \bibinfo{author}{Tawarmalani, M.}, \bibinfo{year}{2017}.
\newblock \bibinfo{title}{Simultaneous convexification of bilinear functions
  over polytopes with application to network interdiction}.
\newblock \bibinfo{journal}{SIAM Journal on Optimization} \bibinfo{volume}{27},
  \bibinfo{pages}{1801--1833}.
\newblock \DOIprefix\doi{10.1137/16M1066166}.
\bibitem[{van {Dobben de Bruyn}(2022)}]{vanDobbenDeBruyn2022arXiv}
\bibinfo{author}{van {Dobben de Bruyn}, J.}, \bibinfo{year}{2022}.
\newblock \bibinfo{title}{Tensor products of convex cones}.
\newblock \bibinfo{howpublished}{arXiv preprint arXiv:2009.11843}.
\bibitem[{El~Housni and Goyal(2017)}]{ElHousniGoyal2017}
\bibinfo{author}{El~Housni, O.}, \bibinfo{author}{Goyal, V.},
  \bibinfo{year}{2017}.
\newblock \bibinfo{title}{Beyond worst-case: A probabilistic analysis of affine
  policies in dynamic optimization}, in: \bibinfo{editor}{Guyon, I.},
  \bibinfo{editor}{Von~Luxburg, U.}, \bibinfo{editor}{Bengio, S.},
  \bibinfo{editor}{Wallach, H.}, \bibinfo{editor}{Fergus, R.},
  \bibinfo{editor}{Vishwanathan, S.}, \bibinfo{editor}{Garnett, R.} (Eds.),
  \bibinfo{booktitle}{Advances in Neural Information Processing Systems},
  \bibinfo{publisher}{Curran Associates}. pp. \bibinfo{pages}{4756--4764}.
\bibitem[{Forcier and Lecl{\`e}re(2022)}]{ForcierLeclere2022}
\bibinfo{author}{Forcier, M.}, \bibinfo{author}{Lecl{\`e}re, V.},
  \bibinfo{year}{2022}.
\newblock \bibinfo{title}{Generalized adaptive partition-based method for
  two-stage stochastic linear programs: Geometric oracle and analysis}.
\newblock \bibinfo{journal}{Operations Research Letters} \bibinfo{volume}{50},
  \bibinfo{pages}{452--457}.
\newblock \DOIprefix\doi{10.1016/j.orl.2022.06.004}.
\bibitem[{Gassmann and Ziemba(1986)}]{GassmannZiemba1986}
\bibinfo{author}{Gassmann, H.}, \bibinfo{author}{Ziemba, W.T.},
  \bibinfo{year}{1986}.
\newblock \bibinfo{title}{A tight upper bound for the expectation of a convex
  function of a multivariate random variable}.
\newblock \bibinfo{journal}{Mathematical Programming Study}
  \bibinfo{volume}{27}, \bibinfo{pages}{39--53}.
\newblock \DOIprefix\doi{10.1007/BFb0121113}.
\bibitem[{Georghiou et~al.(2026)Georghiou, Tsoukalas and
  Wiesemann}]{GeorghiouTsoukalasWiesemann2026}
\bibinfo{author}{Georghiou, A.}, \bibinfo{author}{Tsoukalas, A.},
  \bibinfo{author}{Wiesemann, W.}, \bibinfo{year}{2026}.
\newblock \bibinfo{title}{On the optimality of affine decision rules in
  distributionally robust optimization}.
\newblock \bibinfo{journal}{Management Science} \bibinfo{volume}{72},
  \bibinfo{pages}{1456--1471}.
\newblock \DOIprefix\doi{10.1287/mnsc.2023.00053}.
\bibitem[{Kuhn et~al.(2025)Kuhn, Shafiee and
  Wiesemann}]{KuhnShafieeWiesemann2025}
\bibinfo{author}{Kuhn, D.}, \bibinfo{author}{Shafiee, S.},
  \bibinfo{author}{Wiesemann, W.}, \bibinfo{year}{2025}.
\newblock \bibinfo{title}{Distributionally robust optimization}.
\newblock \bibinfo{journal}{Acta Numerica} \bibinfo{volume}{34},
  \bibinfo{pages}{579--804}.
\newblock \DOIprefix\doi{10.1017/S0962492924000084}.
\bibitem[{Kuhn et~al.(2011)Kuhn, Wiesemann and
  Georghiou}]{KuhnWiesemannGeorghiou2011}
\bibinfo{author}{Kuhn, D.}, \bibinfo{author}{Wiesemann, W.},
  \bibinfo{author}{Georghiou, A.}, \bibinfo{year}{2011}.
\newblock \bibinfo{title}{Primal and dual linear decision rules in stochastic
  and robust optimization}.
\newblock \bibinfo{journal}{Mathematical Programming} \bibinfo{volume}{130},
  \bibinfo{pages}{177--209}.
\newblock \DOIprefix\doi{10.1007/s10107-009-0331-4}.
\bibitem[{Madansky(1959)}]{Madansky1959}
\bibinfo{author}{Madansky, A.}, \bibinfo{year}{1959}.
\newblock \bibinfo{title}{Bounds on the expectation of a convex function of a
  multivariate random variable}.
\newblock \bibinfo{journal}{The Annals of Mathematical Statistics}
  \bibinfo{volume}{30}, \bibinfo{pages}{743--746}.
\newblock \DOIprefix\doi{10.1214/aoms/1177706203}.
\bibitem[{Marandi and den Hertog(2018)}]{MarandiDenHertog2018}
\bibinfo{author}{Marandi, A.}, \bibinfo{author}{den Hertog, D.},
  \bibinfo{year}{2018}.
\newblock \bibinfo{title}{When are static and adjustable robust optimization
  problems with constraint-wise uncertainty equivalent?}
\newblock \bibinfo{journal}{Mathematical Programming} \bibinfo{volume}{170},
  \bibinfo{pages}{555--568}.
\newblock \DOIprefix\doi{10.1007/s10107-017-1166-z}.
\bibitem[{Namioka and Phelps(1969)}]{NamiokaPhelps1969}
\bibinfo{author}{Namioka, I.}, \bibinfo{author}{Phelps, R.R.},
  \bibinfo{year}{1969}.
\newblock \bibinfo{title}{Tensor products of compact convex sets}.
\newblock \bibinfo{journal}{Pacific Journal of Mathematics}
  \bibinfo{volume}{31}, \bibinfo{pages}{469--480}.
\newblock \DOIprefix\doi{10.2140/pjm.1969.31.469}.
\bibitem[{Qi and Yang(2026)}]{QiYang2026}
\bibinfo{author}{Qi, J.}, \bibinfo{author}{Yang, C.}, \bibinfo{year}{2026}.
\newblock \bibinfo{title}{Connecting extreme-point generation and decision
  rules in two-stage distributionally robust optimization}.
\newblock \bibinfo{howpublished}{arXiv preprint arXiv:2608.06821}.
\bibitem[{Rockafellar(1970)}]{Rockafellar1970}
\bibinfo{author}{Rockafellar, R.T.}, \bibinfo{year}{1970}.
\newblock \bibinfo{title}{Convex Analysis}.
\newblock \bibinfo{publisher}{Princeton University Press},
  \bibinfo{address}{Princeton, NJ}.
\bibitem[{Sherali and Alameddine(1992)}]{SheraliAlameddine1992}
\bibinfo{author}{Sherali, H.D.}, \bibinfo{author}{Alameddine, A.},
  \bibinfo{year}{1992}.
\newblock \bibinfo{title}{A new reformulation-linearization technique for
  bilinear programming problems}.
\newblock \bibinfo{journal}{Journal of Global Optimization}
  \bibinfo{volume}{2}, \bibinfo{pages}{379--410}.
\newblock \DOIprefix\doi{10.1007/BF00122429}.
\bibitem[{Tam(1977)}]{Tam1977}
\bibinfo{author}{Tam, B.S.}, \bibinfo{year}{1977}.
\newblock \bibinfo{title}{Some results of polyhedral cones and simplicial
  cones}.
\newblock \bibinfo{journal}{Linear and Multilinear Algebra}
  \bibinfo{volume}{4}, \bibinfo{pages}{281--284}.
\newblock \DOIprefix\doi{10.1080/03081087708817164}.
\bibitem[{Wei and Zhang(2024)}]{WeiZhang2024}
\bibinfo{author}{Wei, N.}, \bibinfo{author}{Zhang, P.}, \bibinfo{year}{2024}.
\newblock \bibinfo{title}{Adjustability in robust linear optimization}.
\newblock \bibinfo{journal}{Mathematical Programming} \bibinfo{volume}{208},
  \bibinfo{pages}{581--628}.
\newblock \DOIprefix\doi{10.1007/s10107-023-02049-w}.
\bibitem[{Zeiss et~al.(2026)Zeiss, Ko{\ss}mann, Schwonnek and
  Pl{\'a}vala}]{ZeissKossmannSchwonnekPlavala2026arXiv}
\bibinfo{author}{Zeiss, J.A.}, \bibinfo{author}{Ko{\ss}mann, G.},
  \bibinfo{author}{Schwonnek, R.}, \bibinfo{author}{Pl{\'a}vala, M.},
  \bibinfo{year}{2026}.
\newblock \bibinfo{title}{Finite de {F}inetti for convex bodies and polynomial
  optimization}.
\newblock \bibinfo{howpublished}{arXiv preprint arXiv:2601.15184}.
\bibitem[{Zhen et~al.(2018)Zhen, den Hertog and Sim}]{ZhenDenHertogSim2018}
\bibinfo{author}{Zhen, J.}, \bibinfo{author}{den Hertog, D.},
  \bibinfo{author}{Sim, M.}, \bibinfo{year}{2018}.
\newblock \bibinfo{title}{Adjustable robust optimization via {Fourier--Motzkin}
  elimination}.
\newblock \bibinfo{journal}{Operations Research} \bibinfo{volume}{66},
  \bibinfo{pages}{1086--1100}.
\newblock \DOIprefix\doi{10.1287/opre.2017.1714}.
\bibitem[{Zhen et~al.(2022)Zhen, Marandi, de~Moor, den Hertog and
  Vandenberghe}]{ZhenMarandiDeMoorDenHertogVandenberghe2022}
\bibinfo{author}{Zhen, J.}, \bibinfo{author}{Marandi, A.},
  \bibinfo{author}{de~Moor, D.}, \bibinfo{author}{den Hertog, D.},
  \bibinfo{author}{Vandenberghe, L.}, \bibinfo{year}{2022}.
\newblock \bibinfo{title}{Disjoint bilinear optimization: A two-stage robust
  optimization perspective}.
\newblock \bibinfo{journal}{INFORMS Journal on Computing} \bibinfo{volume}{34},
  \bibinfo{pages}{2410--2427}.
\newblock \DOIprefix\doi{10.1287/ijoc.2022.1163}.

\end{thebibliography}
\end{document}